\documentclass[11pt]{article}
\usepackage{graphicx}
\usepackage{amsmath,amssymb,amsthm,amsfonts}
\usepackage{cite}
\usepackage{subfig}
\usepackage{needspace}
\usepackage[hidelinks]{hyperref}
\numberwithin{equation}{section}
\newtheorem{theorem}{Theorem}[section]
\newtheorem{lemma}[theorem]{Lemma}
\newtheorem{proposition}[theorem]{Proposition}
\newtheorem{corollary}[theorem]{Corollary}
\theoremstyle{remark}

\newcommand{\R}{\mathbb R}
\newcommand{\N}{\mathbb N}
\newcommand{\dd}{\,dx}
\newcommand{\ds}{\,dS}
\newcommand{\norm}[1]{\left\lVert #1\right\rVert}
\DeclareMathOperator{\dist}{dist}
\DeclareMathOperator{\diver}{div}
\DeclareMathOperator{\ind}{ind}

\allowdisplaybreaks[4]

\makeatletter
\renewenvironment{proof}[1][\proofname]{\par
  \pushQED{\qed}%
  \normalfont\topsep6\p@\@plus6\p@\relax
  \trivlist
  \item[\hskip\labelsep\normalfont\bfseries #1\@addpunct{.}]\ignorespaces
}{%
  \popQED\endtrivlist\@endpefalse
}
\makeatother
\hypersetup{
 pdftitle={Classification of positive solutions for the logarithmic Schr\"odinger equation in convex domains},
 pdfauthor={Wei Ji, Wei Shuai, Ping Yang},
 pdfsubject={Classification of positive solutions and convex domains},
 pdfkeywords={logarithmic Schr\"odinger equation, classification of positive solutions, convex domains, uniqueness, nondegeneracy}
}
\title{Classification of positive solutions for the logarithmic
Schr\"odinger equation in convex domains\thanks {This work is supported by NSFC (No.~12471107).}}
\author{Wei Ji\thanks{School of Mathematics and Statistics, and
Key Laboratory of Nonlinear Analysis \& Applications (Ministry of Education),
Central China Normal University, P.O. Box 71010, Wuhan 430079, P. R. China.
Email:~\texttt{jiwei2020@amss.ac.cn}.}\,\,,
Wei Shuai\thanks{School of Mathematics and Statistics \& Key Laboratory
of Nonlinear Analysis and Applications (Ministry of Education),
Central China Normal University, Wuhan 430079, P. R. China.
Email:~\texttt{wshuai@ccnu.edu.cn}.}\,\, and
Ping Yang\thanks{School of Mathematics and Statistics,
Central China Normal University, Wuhan 430079, P. R. China.
Email:~\texttt{yangping0427@163.com}.}}
\date{}
\begin{document}
\smallbreak\maketitle

\begin{abstract}
We classify all positive $H_0^1(\Omega)$ solutions of
$-\Delta u=u\log u^2$ in convex domains $\Omega\subset\R^N$
with locally $C^{2,\alpha}$ boundary,
where $N\ge1$ and $0<\alpha<1$.
We prove that this equation admits a positive solution if and only if
$\Omega$ is a bounded domain, the whole space or a straight cylinder
with bounded convex cross-section.
In each case, the positive solution is unique and nondegenerate
in $H_0^1(\Omega)$ up to translations, and admits an explicit
representation in terms of Gaussian functions when $\Omega$ is unbounded.
Our results also give a positive answer to an open question of
[M.~Gallo, S.~Mosconi and M.~Squassina, Math. Ann., 2026]
on the uniqueness of positive solutions for this equation
on bounded convex domains.
\end{abstract}

\vskip 0.05truein

Convex domains; Uniqueness; Nondegeneracy

\vskip 0.05truein


\section{Introduction}\label{sec:introduction}

In this paper, we study positive solutions of the following
logarithmic Schr\"odinger equation
\begin{equation}\label{eq:problem}
 -\Delta u=u\log u^2,\ \ u>0\,\ \ \text{in}\ \ \Omega,
 \ \ u\in H_0^1(\Omega),
\end{equation}
where $N\ge1$ and $\Omega\subset\R^N$ is a bounded or unbounded
convex domain. If $\partial\Omega\ne\varnothing$, we suppose that
$\partial\Omega$ is locally of class $C^{2,\alpha}$ for some
$0<\alpha<1$.

Problem \eqref{eq:problem} arises from standing waves of the
logarithmic Schr\"odinger equation
\begin{equation}\label{eq:log-schrodinger}
 i\partial_t\Psi+\Delta\Psi+\Psi\log|\Psi|^2=0
 \,\ \ \text{in}\ \ \R\times\Omega.
\end{equation}
Bia{\l}ynicki-Birula and Mycielski
\cite{BialynickiBirulaMycielski1975,BialynickiBirulaMycielski1976}
first introduced the logarithmic nonlinearity into the
Schr\"odinger equation \eqref{eq:log-schrodinger} to preserve
the separability of noninteracting subsystems.
Cazenave and Haraux \cite{CazenaveHaraux1980} studied the
Cauchy problem for \eqref{eq:log-schrodinger} in $\R^N$,
and Cazenave \cite{Cazenave1983} further proved the orbital
stability of Gaussian standing waves under radial perturbations
when $N\ge2$.
Considering standing waves of the form
\begin{equation}\label{eq:standing-wave}
 \Psi(t,x)=e^{i\omega t}\varphi(x)
 \,\ \ \text{in}\ \ \R\times\Omega,\ \ \omega\in\R,
 \ \ \varphi\in H_0^1(\Omega),
 \ \ \varphi>0\,\ \ \text{in}\ \ \Omega,
\end{equation}
one can reduce \eqref{eq:log-schrodinger} to
\begin{equation}\label{eq:stationary-log}
 -\Delta\varphi+\omega\varphi=\varphi\log\varphi^2
 \,\ \ \text{in}\ \ \Omega.
\end{equation}
Setting $u:=e^{-\omega/2}\varphi$, we then deduce from
\eqref{eq:standing-wave} and \eqref{eq:stationary-log}
that $u$ is a positive solution of \eqref{eq:problem}.

For $\Omega=\R^N$ and $N\ge3$, d'Avenia, Montefusco and
Squassina proved in
\cite[Theorem~1.2]{DAveniaMontefuscoSquassina2014}
that all positive solutions of \eqref{eq:problem} satisfying
$u(x)\to0$ as $|x|\to+\infty$ are translated Gaussian
functions.
For $N=1,2$, the same classification follows from
the radial uniqueness result of Troy \cite{Troy2016}
and the symmetry result of An and Fang
\cite[Theorem~1.3]{AnFang2025}.
Moreover, d'Avenia, Montefusco and Squassina
\cite[Theorem~1.3]{DAveniaMontefuscoSquassina2014}
proved the nondegeneracy of the Gaussian solution
up to translations for $N\ge3$.
Carles and Ferriere \cite{CarlesFerriere2021} studied the
dynamics of solutions to logarithmic Schr\"odinger equations
with fully or partially confining quadratic potentials.
More recently, Li, Mederski and Zeng \cite{LiMederskiZeng2026}
classified the positive ground states for a logarithmic
Schr\"odinger equation in $\R^N$ with a partially confining
quadratic potential.

As for the uniqueness of positive solutions on bounded convex
domains, we first mention some related results for the following
Lane--Emden problem
\begin{equation}\label{eq:lane-emden}
 -\Delta u=u^p,\ \ u>0\,\ \ \text{in}\ \ \Omega,
 \ \ u\in H_0^1(\Omega),
\end{equation}
where $p>1$ and $\Omega\subset\R^2$ is a bounded convex domain.
When $\Omega$ is smooth and strictly convex, Lin \cite{Lin1994}
proved the uniqueness of positive ground states for
\eqref{eq:lane-emden}.
De Marchis, Grossi, Ianni and Pacella
\cite{DeMarchisGrossiIanniPacella2019} further proved that
if $\Omega$ is smooth, then \eqref{eq:lane-emden} admits
a unique positive solution for any sufficiently large $p$.
More recently, Chen, Luo, Peng, Zhong and Zhou
\cite{ChenLuoPengZhongZhou2026} proved that for any $p>1$,
\eqref{eq:lane-emden} admits a unique positive solution
on smooth bounded convex domains in $\R^2$. 
Bartolucci, Cosentino, Dutta and Thizy
\cite{BartolucciCosentinoDuttaThizy2026} established the
same result without any regularity assumption on
$\partial\Omega$.

On bounded convex domains $\Omega\subset\R^N$,
Gallo, Mosconi and Squassina \cite{GalloMosconiSquassina2026}
proved that \eqref{eq:problem} admits a positive solution
$U$ satisfying $D^2(-\log U)>0$ in $\Omega$.
Here $D^2v$ denotes the Hessian matrix of $v$,
and for symmetric matrices $A$ and $B$,
$A>B$ if $A-B$ is positive definite.
See \cite{BrascampLieb1976,Korevaar1983,Kennington1985,KorevaarLewis1987}
for earlier results on the concavity properties of
solutions to elliptic equations.
The uniqueness of positive solutions for \eqref{eq:problem}
was also established in
\cite[Theorem~6.6]{GalloMosconiSquassina2026} when $N=1$.
However, it remained open in
\cite[Remark~1.6]{GalloMosconiSquassina2026}
whether \eqref{eq:problem} admits a unique positive
solution or even a unique positive ground state
when $N\ge2$.
In the present paper, we give a positive answer to this
question for any bounded convex domain $\Omega$ of
class $C^{2,\alpha}$.

In what follows, we consider real-valued functions and
use the convention $0\log0=0$.
Define
\[
 f(s):=s\log s^2,\ \ s\ne0,\ \ f(0):=0.
\]
A function $u\in H_0^1(\Omega)$ is called a distributional
solution of $-\Delta u=f(u)$ in $\Omega$ if
\begin{equation}\label{eq:weak}
 \int_\Omega\nabla u\cdot\nabla\zeta\dd
 =\int_\Omega f(u)\zeta\dd,
 \ \ \forall\,\zeta\in C_c^\infty(\Omega).
\end{equation}
Define the Gaussian functions $G_{d,a}$ by
\begin{equation}\label{eq:gaussian-functions}
 G_{d,a}(\xi):=\exp\Bigl(\frac{d-|\xi-a|^2}{2}\Bigr),
 \ \ \xi,a\in\R^d,\ \ d=0,1,\ldots.
\end{equation}
Here $\R^0=\{0\}$ and $G_{0,0}=1$.
Our first main result characterizes the convex domains $\Omega$
on which \eqref{eq:problem} admits a positive solution and
classifies all positive solutions of \eqref{eq:problem}.

\begin{theorem}\label{thm:classification}
Suppose that $N\ge1$, $0<\alpha<1$, and $\Omega\subset\R^N$
is a convex domain with locally $C^{2,\alpha}$ boundary.
Then \eqref{eq:problem} has a positive solution if and only if
$\Omega=\R^N$ or, after an orthogonal change of coordinates,
\begin{equation}\label{eq:domainclassification}
 \Omega=\omega\times\R^k,
 \ \ 0\le k<N,
\end{equation}
where $\omega\subset\R^{N-k}$ is a bounded convex domain
of class $C^{2,\alpha}$.
Furthermore, the following conclusions hold.

\noindent\textup{(i)} If $k=0$, then $\Omega=\omega$ is bounded
and \eqref{eq:problem} admits a unique positive solution
$U_\omega\in H_0^1(\omega)$.

\noindent\textup{(ii)} If $1\le k<N$, then all positive solutions
of \eqref{eq:problem} on $\omega\times\R^k$ are given by
\begin{equation}\label{eq:cylinderprofile}
 Q_a(z):=U_\omega(x)G_{k,a}(y),
 \ \ z=(x,y)\in\omega\times\R^k,\ \ a\in\R^k,
\end{equation}
where $U_\omega$ is given by \textup{(i)}.

\noindent\textup{(iii)} If $\Omega=\R^N$, then all positive
solutions of \eqref{eq:problem} are the translated Gaussian functions
\begin{equation}\label{eq:wholegaussians}
 G_{N,a}(z)=\exp\Bigl(\frac{N-|z-a|^2}{2}\Bigr),
 \ \ z\in\R^N,\ \ a\in\R^N.
\end{equation}
\end{theorem}

Since $G_{0,0}=1$, \eqref{eq:cylinderprofile} remains
valid for $k=0$ if we set $Q_0:=U_\omega$.
It follows from \eqref{eq:cylinderprofile}
and \eqref{eq:wholegaussians} that the positive solution
of \eqref{eq:problem} is unique up to translations
when $\Omega=\R^N$ or $\Omega=\omega\times\R^k$
with $1\le k<N$.

When $\Omega$ is bounded, it suffices to prove
Theorem~\ref{thm:classification} for $N\ge2$, since
the case $N=1$ follows from
\cite[Theorem~6.6]{GalloMosconiSquassina2026}.
The key is to construct a positive solution $U$
of \eqref{eq:problem} satisfying
\[
 D^2W>I\,\ \ \text{in}\ \ \Omega,\ \ W:=-\log U,
\]
where $I$ is the identity matrix.
If $\Omega$ is uniformly convex, it follows from
\cite[Theorem~1.1]{GalloMosconiSquassina2026} that there exists
a positive solution $U$ of \eqref{eq:problem}
such that $D^2W>0$ in $\Omega$.
Using the boundary estimates for $U$ and the uniform
convexity of $\Omega$, we then prove that the smallest
eigenvalue of $D^2W(x)$ attains its minimum $m>0$
at some $x_*\in\Omega$.
Let $e$ be a unit eigenvector of $D^2W(x_*)$
corresponding to $m$.
Since $W_{ee}$ also attains its minimum at $x_*$,
differentiating the equation $\Delta W=|\nabla W|^2-2W$
twice in the direction $e$, we then obtain that
\[
 0\le\Delta W_{ee}(x_*)=2m^2-2m,
\]
which implies that $m\ge1$.
For a general bounded convex domain $\Omega$, we construct
a positive solution $U$ of \eqref{eq:problem} satisfying
$D^2W\ge I$ in $\Omega$ by approximating $\Omega$
by smooth uniformly convex domains.
By the strong minimum principle and the fact that
$W(x)\to+\infty$ as $\dist(x,\partial\Omega)\searrow0$,
we further prove that $D^2W>I$ in $\Omega$.

To prove the uniqueness of positive solutions for
\eqref{eq:problem}, let $V$ be any positive solution
of \eqref{eq:problem} on $\Omega$ and set $h:=\log(V/U)$.
Applying the Bochner formula to $h$ and integrating
against $V^2$, we then derive the following weighted
integral identity
\[
 \int_\Omega V^2\bigl[|D^2h|^2+
 2(D^2W-I)(\nabla h,\nabla h)\bigr]\dd=0,
\]
where $|M|$ denotes the Hilbert--Schmidt norm of a matrix $M$.
This identity is related to the curvature method of
Bakry and \'Emery \cite{BakryEmery1985}.
Since $D^2W>I$ in $\Omega$, we conclude that
$\nabla h=0$ in $\Omega$.
It then follows from \eqref{eq:problem} that
$U=V$ in $\Omega$.

Define the translation space of a convex domain
$\Omega\subset\R^N$ by
\begin{equation}\label{eq:translationspace}
 \mathcal L(\Omega):=\{e\in\R^N:\,\Omega+te=\Omega
 \ \ \text{for any}\ \ t\in\R\}.
\end{equation}
Suppose now that $\Omega$ is unbounded, $\Omega\ne\R^N$
and \eqref{eq:problem} admits a positive solution $u$.
To derive \eqref{eq:domainclassification}, we prove that any
$e\in\R^N$ satisfying
\[
 \overline\Omega+te\subset\overline\Omega
 \ \ \text{for any}\ \ t\ge0
\]
belongs to $\mathcal L(\Omega)$.
For this purpose, we derive the following Pohozaev identity
\[
 \int_{\partial\Omega}(\partial_\nu u)^2(-e\cdot\nu)\ds=0,
\]
where $\nu$ denotes the exterior unit normal to $\partial\Omega$.
Since $\Omega$ is convex, we have $e\cdot\nu\le0$
on $\partial\Omega$.
Noting that $\partial_\nu u<0$ on $\partial\Omega$,
we then conclude that $e\cdot\nu=0$ on $\partial\Omega$
and hence $e\in\mathcal L(\Omega)$.
This implies that $\Omega\cap\mathcal L(\Omega)^\perp$
is bounded, which yields \eqref{eq:domainclassification}.
For related nonexistence results in unbounded domains,
see \cite{EstebanLions1982}.

Finally, to prove \eqref{eq:cylinderprofile}, we consider
any positive solution $v$ of \eqref{eq:problem} on
$\Omega=\omega\times\R^k$, where $1\le k<N$.
Differentiating \eqref{eq:problem} with respect to $y_j$,
we then obtain that
\[
 \diver(v^2\nabla h_j)=0\,\ \ \text{in}\ \ \Omega,
 \ \ j=1,\ldots,k,
\]
where $h_j:=\partial_{y_j}\log v+y_j$.
We use cutoff functions near $\partial\omega$ and
at infinity in $\R^k$ to prove that each $h_j$
is constant in $\Omega$.
Integrating $\partial_{y_j}\log v=h_j-y_j$
with respect to $y_j$ for $j=1,\ldots,k$,
we then obtain that
\[
 v(x,y)=U(x)G_{k,a}(y)
 \,\ \ \text{in}\ \ \omega\times\R^k,
\]
where $a\in\R^k$ and $U\in H_0^1(\omega)$ is
a positive solution of \eqref{eq:problem} on $\omega$.
The uniqueness of positive solutions for \eqref{eq:problem}
on $\omega$ therefore yields that $U=U_\omega$.

Our second main result is concerned with the nondegeneracy
and spectral properties of positive solutions for
\eqref{eq:problem}.
Define the linearized operator at a positive solution
$u$ of \eqref{eq:problem} by
\begin{equation}\label{eq:linearized}
 L_u:=-\Delta-\log u^2-2
 \,\ \ \text{in}\ \ \Omega.
\end{equation}
Its self-adjoint realization in $L^2(\Omega)$ is
determined by the quadratic form
\begin{equation}\label{eq:quadraticform}
 q_u[\phi]:=\int_\Omega|\nabla\phi|^2\dd
 -\int_\Omega(\log u^2+2)\phi^2\dd,
 \ \ \phi\in\mathcal X_u,
\end{equation}
where the domain of $q_u$ is given by
\[
 \mathcal X_u:=\left\{\phi\in H_0^1(\Omega):\,
 \int_\Omega|\log u^2|\phi^2\dd<\infty\right\}.
\]
We shall prove that $q_u$ is closed and bounded below
on $\mathcal X_u$. Moreover, if $\Omega$ is bounded,
then $\mathcal X_u=H_0^1(\Omega)$.

\begin{theorem}\label{thm:globalspectrum}
Suppose that $N\ge1$, $0<\alpha<1$,
$\Omega\subset\R^N$ is a convex domain with locally
$C^{2,\alpha}$ boundary, and $u$ is a positive solution
of \eqref{eq:problem}.
Then $u$ is nondegenerate in $H_0^1(\Omega)$ up to
translations in the sense that
\begin{equation}\label{eq:globalnullspace}
 \ker L_u=\{e\cdot\nabla u:\,e\in\mathcal L(\Omega)\},
 \ \ \dim\ker L_u=\dim\mathcal L(\Omega).
\end{equation}
Moreover, $L_u$ has compact resolvent in $L^2(\Omega)$
and its only negative eigenvalue is the simple eigenvalue
$-2$. In particular, $\ind(u)=1$.
Furthermore,
\begin{equation}\label{eq:globalcurvature}
 \begin{gathered}
  D^2(-\log u)\ge I\,\ \ \text{in}\ \ \Omega;\ \
  \ker\bigl(D^2(-\log u)(z)-I\bigr)=\mathcal L(\Omega),
  \ \ \forall\,z\in\Omega.
 \end{gathered}
\end{equation}
\end{theorem}

To prove Theorem~\ref{thm:globalspectrum}, we first
determine the nonpositive eigenvalues of $L_U$,
where $U$ is the unique positive solution of
\eqref{eq:problem} on a bounded convex domain $\Omega$.
Let $\phi$ be an eigenfunction of $L_U$ corresponding
to an eigenvalue $\lambda\le0$ and set $\psi:=\phi/U$.
We deduce from \eqref{eq:problem} and
\eqref{eq:linearized} that
\[
 -\diver(U^2\nabla\psi)=(\lambda+2)U^2\psi
 \,\ \ \text{in}\ \ \Omega.
\]
Applying the Bochner formula to $\psi$, we then derive
the following weighted integral identity
\[
 \int_\Omega U^2\bigl\{|D^2\psi|^2+
 [2D^2W-(\lambda+2)I](\nabla\psi,\nabla\psi)\bigr\}\dd=0,
\]
where $W=-\log U$.
Since $D^2W>I$ in $\Omega$ and $\lambda\le0$,
we conclude that $\nabla\psi=0$ in $\Omega$ and hence
$\phi=cU$ for some constant $c\ne0$.
It then follows that $\lambda=-2$, since $L_UU=-2U$.
This proves the nondegeneracy of $U$ in $H_0^1(\Omega)$
and $\ind(U)=1$.

For $\Omega=\omega\times\R^k$ with $1\le k<N$,
we derive from \eqref{eq:cylinderprofile} and
\eqref{eq:linearized} that
\[
 L_{Q_a}=L_{U_\omega}-\Delta_y+|y-a|^2-k
 \,\ \ \text{in}\ \ \omega\times\R^k.
\]
Applying the spectral properties of $L_{U_\omega}$
and the Hermite functions on $\R^k$, we then establish
\eqref{eq:globalnullspace} on $\omega\times\R^k$.
For $\Omega=\R^N$, we also obtain \eqref{eq:globalnullspace}
by the Hermite eigenfunctions of $L_{G_{N,a}}$.
Finally, since $D^2(-\log U_\omega)>I$ in $\omega$
and $D^2(-\log G_{d,a})=I$ in $\R^d$ for any $d\ge1$,
we deduce from \eqref{eq:cylinderprofile} and
\eqref{eq:wholegaussians} that \eqref{eq:globalcurvature}
holds.

The study of \eqref{eq:problem} is also closely related to the
logarithmic Sobolev inequality.
Recall that Gross \cite{Gross1975} established the logarithmic
Sobolev inequality for the Gaussian measure.
Carlen \cite{Carlen1991} proved that any positive function
attaining equality in the logarithmic Sobolev inequality
on $\R^N$ with respect to Lebesgue measure is a Gaussian
function.
As a consequence of Theorem~\ref{thm:classification},
we determine the convex domains on which the energy
admits a minimizer under a prescribed $L^2$ constraint
and classify all such minimizers.
We also establish a sharp logarithmic Sobolev inequality
and characterize all equality cases.
Define for any open set $D\subset\R^d$ with $d\ge1$,
\begin{equation}\label{eq:energyspace}
 \mathcal W(D):=\left\{v\in H_0^1(D):\,
 \int_Dv^2|\log v^2|\dd<\infty\right\}
\end{equation}
and
\begin{equation}\label{eq:logenergy}
 \mathcal E_D(v):=\frac12\int_D|\nabla v|^2\dd
 -\frac12\int_Dv^2\log v^2\dd
 +\frac12\int_Dv^2\dd,
 \ \ v\in\mathcal W(D).
\end{equation}
Here $v^2\log v^2=v^2|\log v^2|=0$ at $v=0$.
If \eqref{eq:problem} admits a positive solution $u$,
we set
\begin{equation}\label{eq:solutionmass}
 M_\Omega:=\norm{u}_{L^2(\Omega)}^2.
\end{equation}

\begin{corollary}\label{cor:variational}
Suppose that $N\ge1$, $0<\alpha<1$, and $\Omega\subset\R^N$
is a convex domain with locally $C^{2,\alpha}$ boundary.
Then for any $\rho>0$, $\mathcal E_\Omega$ admits
a minimizer on
\begin{equation}\label{eq:massconstraint}
 \mathcal S_\rho(\Omega):=\left\{v\in\mathcal W(\Omega):\,
 \norm{v}_{L^2(\Omega)}^2=\rho\right\}
\end{equation}
if and only if \eqref{eq:problem} admits a positive solution.
Moreover, if $u$ is a positive solution of \eqref{eq:problem},
then
\begin{equation}\label{eq:massminimum}
 \min_{v\in\mathcal S_\rho(\Omega)}\mathcal E_\Omega(v)
 =\frac{\rho}{2}\left(1-\log\frac{\rho}{M_\Omega}\right),
\end{equation}
and all minimizers are given by
\begin{equation}\label{eq:massminimizers}
 v=\pm\sqrt{\frac{\rho}{M_\Omega}}\,u(\cdot-b),
 \ \ b\in\mathcal L(\Omega).
\end{equation}
In particular,
\begin{equation}\label{eq:sharplogineq}
 \int_\Omega v^2\log v^2\dd
 \le\int_\Omega|\nabla v|^2\dd-\log M_\Omega,
 \ \ \forall\,v\in\mathcal S_1(\Omega),
\end{equation}
where equality holds if and only if $v$ is given by
\eqref{eq:massminimizers} with $\rho=1$.
\end{corollary}

The paper is organized as follows. In Section~\ref{sec:bounded},
we prove the existence and uniqueness of positive solutions for
\eqref{eq:problem} on bounded convex domains $\Omega$ and establish
the strict inequality $D^2(-\log U)>I$ in $\Omega$.
Section~\ref{sec:classification} is devoted to the proofs of
Theorem~\ref{thm:classification} and Corollary~\ref{cor:variational}.
In Section~\ref{sec:cylinderspectrum}, we complete the proof of
Theorem~\ref{thm:globalspectrum}.

\section{Positive solutions in bounded convex domains}\label{sec:bounded}

In this section, we consider positive solutions of
\eqref{eq:problem} in bounded convex domains.
The main purpose of this section is to prove the following
proposition, which yields \textup{(i)} of
Theorem~\ref{thm:classification}.

\begin{proposition}\label{thm:bounded}
Suppose $N\ge1$, $0<\alpha<1$, and $\Omega\subset\R^N$ is a
bounded convex domain with boundary of class $C^{2,\alpha}$.
Then \eqref{eq:problem} has a unique positive solution $U$
satisfying
\begin{equation}\label{eq:boundedcurvature}
 D^2W>I\,\ \ \text{in}\ \ \Omega,
 \ \ W:=-\log U.
\end{equation}
\end{proposition}

We first establish the boundary estimates
for nontrivial nonnegative solutions of \eqref{eq:weak}
in $H_0^1(\Omega)$ on bounded and unbounded domains in the following lemma. 
When $\partial\Omega\ne\varnothing$, define
\begin{equation}\label{eq:boundarydistance}
 d(x):=\dist(x,\partial\Omega),
 \ \ x\in\overline\Omega,
\end{equation}
and denote by $\nu$ the exterior unit normal
to $\partial\Omega$.

\begin{lemma}\label{lem:boundary}
Suppose that $0<\alpha<1$, $\Omega\subset\R^N$ is a connected
domain with locally $C^{2,\alpha}$ boundary, and
$u\in H_0^1(\Omega)$ is a nontrivial nonnegative solution
of \eqref{eq:weak}.
Then
\begin{equation}\label{eq:regularity}
 u\in C^{2,\alpha}_{\mathrm{loc}}(\overline\Omega)
 \cap C^\infty(\Omega);
 \ \ u>0\,\ \ \text{in}\ \ \Omega;
 \ \ \partial_\nu u<0\,\ \ \text{on}\ \ \partial\Omega, 
\end{equation}
and
$u/d$ extends to a positive $C^{1,\alpha}$ function
on a neighborhood of each point of $\partial\Omega$
in $\overline\Omega$.
Moreover, if $\Omega$ is bounded, then
$u\in C^{2,\alpha}(\overline\Omega)$
and there exist $c_u,C_u>0$ such that
\begin{equation}\label{eq:distance}
 c_ud(z)\le u(z)\le C_ud(z)
 \,\ \ \text{in}\ \ \Omega.
\end{equation}
\end{lemma}

\begin{proof}
For any $r\in(2,2^*)$, where
\[
 2^*:=\begin{cases}
 \dfrac{2N}{N-2}, & N\ge3,\\
 +\infty, & N\le2,
 \end{cases}
\]
we have
\[
H_0^1(\Omega)\hookrightarrow L^r(\Omega);\ \ 
|f(s)|\le C_r(1+|s|^{r-1}),
 \ \ s\in\R.
\]
Since $u\in H_0^1(\Omega)$, we obtain that
$f(u)\in L^{r/(r-1)}_{\mathrm{loc}}(\overline\Omega)$.
By the density of $C_c^\infty(\Omega)$ in $H_0^1(\Omega)$,
we obtain from H\"older's inequality that
\eqref{eq:weak} holds for any
$\zeta\in H_0^1(\Omega)$ satisfying
$\operatorname{supp}\zeta\subset B_R(0)$
for some $R>0$.
Here the approximating functions can be chosen
to have support in a fixed ball.
Define
\[
a(x):=2\log^+u(x),\ \  x\in\Omega,
\]
where $\log^+t:=\max\{\log t,0\},\ \ t>0$,
and $\log^+0:=0$.
For any $\max\{N/2,1\}<q<+\infty$, we have
\[
 \|a\|_{L^q(\Omega)}^q
 \le C_q\|u\|_{L^2(\Omega)}^2<\infty.
\]
Fix $x_0\in\overline\Omega$ and define
\[
D_t:=\Omega\cap B_t(x_0).
\]
Choose $R>0$ sufficiently small such that
$B_{2R}(x_0)\subset\Omega$ if $x_0\in\Omega$,
and $\partial\Omega\cap B_{2R}(x_0)$ is the graph
of a $C^{2,\alpha}$ function in suitable coordinates
if $x_0\in\partial\Omega$.
Since $-\Delta u\le au$ and $u$ has zero trace on
$\partial\Omega$, we deduce from
\cite[Chapter~8]{GilbargTrudinger2001} that
\[
 \|u\|_{L^\infty(D_R)}
 \le C\|u\|_{L^2(D_{2R})}.
\]
Thus, $u\in L^\infty_{\mathrm{loc}}(\overline\Omega)$
and $f(u)\in L^\infty_{\mathrm{loc}}(\overline\Omega)$.

We first prove that
$u\in C^{2,\alpha}_{\mathrm{loc}}(\overline\Omega)$
and that $u\in C^{2,\alpha}(\overline\Omega)$
if $\Omega$ is bounded.
Applying the local interior and boundary estimates 
\cite[Chapter~9]{GilbargTrudinger2001},
we then obtain that
\[
 \|u\|_{W^{2,p}(D_R)}
 \le C_p\left(
 \|f(u)\|_{L^p(D_{2R})}
 +\|u\|_{L^p(D_{2R})}
 \right)<\infty
 \ \ \text{for any}\ \ 1<p<\infty.
\]
For any $p>N/(1-\alpha)$, the Sobolev embedding
$
 W^{2,p}_{\mathrm{loc}}(\overline\Omega)
 \hookrightarrow C^{1,\alpha}_{\mathrm{loc}}(\overline\Omega)
$
yields that $u\in C^{0,1}_{\mathrm{loc}}(\overline\Omega)$.
Set 
\[
M:=1+\|u\|_{L^\infty(D_{2R})}.
\]
Since $f\in C^{0,\alpha}([0,M])$, we conclude that
$f(u)\in C^{0,\alpha}(\overline{D_{2R}})$.
Applying the local interior and boundary Schauder
estimates \cite[Chapter~6]{GilbargTrudinger2001},
we then obtain that
\[
 \|u\|_{C^{2,\alpha}(\overline{D_R})}
 \le C\left(
 \|u\|_{L^\infty(D_{2R})}
 +\|f(u)\|_{C^{0,\alpha}(\overline{D_{2R}})}
 \right)<\infty.
\]
Since $x_0\in\overline\Omega$ is arbitrary, we have
$u\in C^{2,\alpha}_{\mathrm{loc}}(\overline\Omega)$.
If $\Omega$ is bounded, the compactness of $\overline\Omega$
yields that $u\in C^{2,\alpha}(\overline\Omega)$.
This proves the
$C^{2,\alpha}_{\mathrm{loc}}(\overline\Omega)$
regularity of $u$ in \eqref{eq:regularity}
and the $C^{2,\alpha}(\overline\Omega)$
regularity of $u$ when $\Omega$ is bounded.

We next prove that $u>0$ in $\Omega$
and $\partial_\nu u<0$ on $\partial\Omega$.
Define
\[
g(s):=-2s\log s,\ \ s>0;\ \ g(0):=0.
\]
Then $u$ is a nontrivial nonnegative solution of
$\Delta u-g(u)=0$ in the connected domain $\Omega$.
We first consider the case $N\ge2$.
Since $g$ is increasing on $[0,e^{-1}]$ and
\[
 \int_0^{e^{-1}}\frac{ds}{\sqrt{2\int_0^s g(t)\,dt}}
 =\int_0^{e^{-1}}\frac{ds}{s\sqrt{1-\log s^2}}
 =+\infty,
\]
we deduce from \cite[Theorem~$1'$]{PucciSerrinZou1999} that
\[
 u>0\,\ \ \text{in}\ \ \Omega.
\]
If $\partial\Omega\ne\varnothing$, since $u=0$ on
$\partial\Omega$ and $\Omega$ satisfies the interior sphere
condition at each point of $\partial\Omega$,
we further obtain from
\cite[Corollary~$1'$]{PucciSerrinZou1999} that
\[
 \partial_\nu u<0\,\ \ \text{on}\ \ \partial\Omega.
\]
For $N=1$, applying the same results to
$\widetilde u(x,t):=u(x)$ in $\Omega\times\R$,
we then obtain the same conclusions.
Since $f\in C^\infty((0,+\infty))$, we conclude from
\cite[Theorem~6.17]{GilbargTrudinger2001} that
$u\in C^\infty(\Omega)$.
This proves \eqref{eq:regularity}.

We finally prove the boundary regularity of $u/d$.
Choose a sufficiently small neighborhood $\mathcal U$
of an arbitrary point of $\partial\Omega$ such that
in suitable coordinates,
\[
\begin{aligned}
\Omega\cap\mathcal U
=\{(x',x_N)\in\mathcal U:\,x_N>\rho(x')\},\ \
u,d\in C^{2,\alpha}(\overline{\Omega\cap\mathcal U}).
\end{aligned}
\]
Set 
\[
t:=x_N-\rho(x').
\]
For any $v\in C^{2,\alpha}(\overline{\Omega\cap\mathcal U})$
satisfying $v=0$ on $\partial\Omega\cap\mathcal U$,
the fundamental theorem of calculus yields that
\begin{equation}\label{eq:division}
\frac{v(x',\rho(x')+t)}{t}
=\int_0^1
\partial_Nv(x',\rho(x')+\theta t)\,d\theta.
\end{equation}
It follows from \eqref{eq:division} that
$v/t$ extends to a function in
$C^{1,\alpha}(\overline{\Omega\cap\mathcal U})$.
Since $d/t$ extends to a positive function on
$\overline{\Omega\cap\mathcal U}$,
applying \eqref{eq:division} to $u$ and $d$,
we then obtain that
\[
\frac ud=\frac{u/t}{d/t}
\in C^{1,\alpha}(\overline{\Omega\cap\mathcal U}).
\]
Moreover, we deduce from \eqref{eq:regularity}
and \eqref{eq:division} that the extension of $u/d$
to $\overline{\Omega\cap\mathcal U}$ satisfies
\[
\frac ud=-\partial_\nu u>0
\,\ \ \text{on}\ \ \partial\Omega\cap\mathcal U.
\]
This proves that $u/d$ extends to a positive
$C^{1,\alpha}$ function on a neighborhood of each point
of $\partial\Omega$ in $\overline\Omega$.
If $\Omega$ is bounded, we further obtain that
\[
0<\min_{\overline\Omega}\frac ud
\le\max_{\overline\Omega}\frac ud<\infty
\]
since $u/d$ is positive and continuous on $\overline\Omega$.
This proves \eqref{eq:distance}, which completes the proof of
Lemma~\ref{lem:boundary}.
\end{proof}

To prove \eqref{eq:boundedcurvature}, we first consider
positive solutions of \eqref{eq:problem}
on uniformly convex domains.
Define the tangent space $T_y\partial\Omega$
and the bilinear form $\mathrm{II}_y$ by
\[
 T_y\partial\Omega
 :=\{\tau\in\R^N:\,\tau\cdot\nu(y)=0\},
 \ \ y\in\partial\Omega;\ \ \mathrm{II}_y(\tau,\sigma)
 :=\langle D_\tau\nu(y),\sigma\rangle,
 \ \ \tau,\sigma\in T_y\partial\Omega,
\]
where $D_\tau\nu(y)$ denotes the derivative of $\nu$
along $\partial\Omega$ at $y$ in the direction $\tau$.
We call $\Omega$ uniformly convex if there exists
a constant $\kappa_*>0$ such that
\begin{equation}\label{eq:uniformconvexity}
 \mathrm{II}_y(\tau,\tau)\ge\kappa_*|\tau|^2,
 \ \ y\in\partial\Omega,\ \ \tau\in T_y\partial\Omega.
\end{equation}

\begin{lemma}\label{lem:uniformconvex}
Suppose $N\ge2$, $0<\alpha<1$, and $\Omega\subset\R^N$
is a bounded uniformly convex domain
with boundary of class $C^{2,\alpha}$.
Let $U$ be a positive solution of \eqref{eq:problem}
satisfying $D^2(-\log U)>0$ in $\Omega$.
Then
\begin{equation}\label{eq:uniformhessian}
 D^2(-\log U)\ge I\,\ \ \text{in}\ \ \Omega.
\end{equation}
\end{lemma}

\begin{proof}
Set
\[
 H:=D^2W\,\ \ \text{in}\ \ \Omega,
\]
where $W=-\log U$, and denote by $\lambda_{\min}(H(x))$ the smallest
eigenvalue of $H(x)$.
Recall that $d(x)=\dist(x,\partial\Omega)$ is defined in
\eqref{eq:boundarydistance}.
We first show that
\begin{equation}\label{eq:boundaryhessian}
 \lambda_{\min}(H(x))\longrightarrow+\infty
 \ \ \text{as}\ \ d(x)\searrow0.
\end{equation}
For any $x\in\Omega$ sufficiently close to $\partial\Omega$, write
\[
 x=y-t\nu(y),\ \ y\in\partial\Omega,\ \ t=d(x)>0.
\]
Define
\[
 a(y):=-\partial_\nu U(y),\ \ y\in\partial\Omega.
\]
It follows from Lemma~\ref{lem:boundary} that
$U\in C^{2,\alpha}(\overline\Omega)$ and
$\min_{\partial\Omega}a>0$.
Differentiating the boundary identity
$U|_{\partial\Omega}=0$ twice in the tangential direction
$\tau$ at $y$, we then obtain that
\begin{equation}\label{eq:boundarytangentialhessian}
 \langle D^2U(y)\tau,\tau\rangle
 =-a(y)\,\mathrm{II}_y(\tau,\tau),
 \ \ y\in\partial\Omega,\ \ \tau\in T_y\partial\Omega.
\end{equation}
Taylor's formula at $y$ yields that
\begin{equation}\label{eq:taylorexpansion}
\begin{aligned}
&U(x)=a(y)t+O(t^2);
\ \ \nabla U(x)=-a(y)\nu(y)+O(t);\\
&D^2U(x)=D^2U(y)+O(t^\alpha),
\ \ \text{uniformly for}\ \ y\in\partial\Omega
\ \ \text{as}\ \ t\searrow0.
\end{aligned}
\end{equation}
Since $W=-\log U$, we have
\begin{equation}\label{eq:loghessianidentity}
 H(x)=D^2W(x)
 =-\frac{D^2U(x)}{U(x)}
 +\frac{\nabla U(x)\otimes\nabla U(x)}{U(x)^2}
 \,\ \ \text{in}\ \ \Omega.
\end{equation}
Applying \eqref{eq:uniformconvexity}, we then deduce from
\eqref{eq:boundarytangentialhessian}, \eqref{eq:taylorexpansion}
and \eqref{eq:loghessianidentity} that there exist
constants $C,t_0>0$ such that
\begin{equation}\label{eq:hessianblocks}
 \langle H(x)\nu(y),\nu(y)\rangle\ge\frac1{2t^2},
 \ \ \langle H(x)\tau,\tau\rangle\ge\frac{\kappa_*}{2t}|\tau|^2,
 \ \ |\langle H(x)\nu(y),\tau\rangle|\le\frac Ct|\tau|
\end{equation}
for any $y\in\partial\Omega$, $\tau\in T_y\partial\Omega$
and $0<t<t_0$, where $x=y-t\nu(y)$.
For the tangential estimate, we obtain from
\eqref{eq:boundarytangentialhessian} and
\eqref{eq:taylorexpansion} that
\[
 -\frac{\langle D^2U(x)\tau,\tau\rangle}{U(x)}
 =\frac{\mathrm{II}_y(\tau,\tau)}t
 +\bigl(O(t^{\alpha-1})+O(1)\bigr)|\tau|^2,
\]
where the remainder is $o(t^{-1})|\tau|^2$
as $t\searrow0$, uniformly for $y\in\partial\Omega$
and $\tau\in T_y\partial\Omega$.
Applying Young's inequality, we then derive from
\eqref{eq:hessianblocks} that, after decreasing $t_0$ if necessary,
for any $s\in\R$, $y\in\partial\Omega$,
$\tau\in T_y\partial\Omega$ and $0<t<t_0$, 
\begin{equation}\label{eq:hessianquadraticbound}
 \langle H(x)(s\nu(y)+\tau),s\nu(y)+\tau\rangle
 \ge\frac{s^2}{4t^2}
 +\left(\frac{\kappa_*}{2t}-4C^2\right)|\tau|^2
 \ge\frac{\kappa_*}{4t}(s^2+|\tau|^2).
\end{equation}
For any $\xi\in\R^N$, write $\xi=s\nu(y)+\tau$,
where $s\in\R$ and $\tau\in T_y\partial\Omega$.
Since $|\xi|^2=s^2+|\tau|^2$ and $t=d(x)$,
we deduce from \eqref{eq:hessianquadraticbound} that
\[
 \lambda_{\min}(H(x))\ge\frac{\kappa_*}{4d(x)}
 \ \ \text{for any}\ \ x\in\Omega
 \ \ \text{satisfying}\ \ 0<d(x)<t_0.
\]
This proves \eqref{eq:boundaryhessian}.

We now prove \eqref{eq:uniformhessian}.
It follows from \eqref{eq:problem} that
\begin{equation}\label{eq:Wequation}
 \Delta W=|\nabla W|^2-2W
 \,\ \ \text{in}\ \ \Omega.
\end{equation}
Since $\Omega$ is bounded and $H>0$ in $\Omega$,
we conclude from \eqref{eq:boundaryhessian} that
there exists $x_*\in\Omega$ such that
\begin{equation}\label{eq:hessian-minimum}
 m:=\min_{x\in\Omega}\lambda_{\min}(H(x))
 =\lambda_{\min}(H(x_*))>0.
\end{equation}
Choose a unit eigenvector $e$ of $H(x_*)$
corresponding to $m$.
Differentiating \eqref{eq:Wequation} twice
in the fixed direction $e$, we then obtain that
\begin{equation}\label{eq:directionalequation}
 (\Delta-2\nabla W\cdot\nabla)W_{ee}
 =2|D^2W\,e|^2-2W_{ee}
 \,\ \ \text{in}\ \ \Omega.
\end{equation}
It follows from \eqref{eq:hessian-minimum} that
$W_{ee}\ge m$ in $\Omega$ and $W_{ee}(x_*)=m$,
and hence
\[
 \nabla W_{ee}(x_*)=0,
 \ \ \Delta W_{ee}(x_*)\ge0.
\]
Evaluating \eqref{eq:directionalequation} at $x_*$,
we then obtain that
\[
 0\le2m^2-2m.
\]
Since $m>0$, we conclude that $m\ge1$.
This proves \eqref{eq:uniformhessian}, which completes
the proof of Lemma~\ref{lem:uniformconvex}.
\end{proof}

We next construct a positive solution $U$ of
\eqref{eq:problem} satisfying \eqref{eq:uniformhessian}
on a bounded convex domain with $C^{2,\alpha}$ boundary 
in the following lemma. 

\begin{lemma}\label{prop:reference}
Suppose that $N\ge1$, $0<\alpha<1$, and $\Omega\subset\R^N$ is a bounded convex
domain with boundary of class $C^{2,\alpha}$.
Then \eqref{eq:problem} has a positive solution
$U\in H_0^1(\Omega)\cap C^{2,\alpha}(\overline\Omega)$ such that
\begin{equation}\label{eq:referencehessian}
D^2(-\log U)\ge I\,\ \ \text{in}\ \ \Omega.
\end{equation}
\end{lemma}

\begin{proof}
We first consider the case $N=1$, so that $\Omega$
is an interval.
We deduce from
\cite[Theorem~6.6 and (6.8)--(6.9)]{GalloMosconiSquassina2026}
that \eqref{eq:problem} has a positive solution $U$ satisfying
\[
 C=\frac12(U')^2+\frac12U^2(\log U^2-1)
 \,\ \ \text{in}\ \ \Omega,
\]
where $C$ is a constant.
It follows from Lemma~\ref{lem:boundary} that
at each endpoint of the interval $\Omega$,
\[
C=\tfrac12|U'|^2>0.
\]
Consequently,
\[
(-\log U)''=1+\frac{2C}{U^2}>1\,\ \ \text{in}\ \ \Omega.
\]
This proves the existence of $U$ and \eqref{eq:referencehessian}
when $N=1$.

We next consider the case $N\ge2$.
Define the Hausdorff distance between nonempty compact sets
$K_1,K_2\subset\R^N$ by
\[
 d_H(K_1,K_2)
 :=\max\left\{
 \sup_{x\in K_1}\operatorname{dist}(x,K_2),
 \sup_{y\in K_2}\operatorname{dist}(y,K_1)
 \right\}.
\]
After translating $\Omega$, fix balls $B_r,B_R$
centered at the origin such that
$\overline{B_r}\subset\Omega$ and
$\overline\Omega\subset B_{R/2}$.
Since $0\in\Omega$, we have
$\overline\Omega\Subset(1+j^{-1})\Omega$
for each integer $j\ge1$.
Applying \cite[Proposition~2.1(i)]{GalloSquassina2025}
to $(1+j^{-1})\Omega$, we then choose smooth uniformly
convex domains $\Omega_j$ such that
\begin{equation}\label{eq:domain-inclusions}
 \overline\Omega\subset\Omega_j
 \subset(1+j^{-1})\Omega\subset B_R,
 \ \ j\ge1.
\end{equation}
We deduce from \eqref{eq:domain-inclusions} that
\begin{equation}\label{eq:domainapproximation}
\begin{aligned}
 \Omega\subset\Omega_j,
 \ \ B_r\subset\Omega_j\subset B_R;\ \
 d_H(\overline{\Omega_j},\overline\Omega)\to0
 \ \ \text{as}\ \ j\to\infty.
\end{aligned}
\end{equation}
It follows from \cite[Theorem~1.1]{GalloMosconiSquassina2026}
that for each $j\ge1$, \eqref{eq:problem} on $\Omega_j$
has a positive solution $U_j\in H_0^1(\Omega_j)$ satisfying
\[
 D^2(-\log U_j)>0\,\ \ \text{in}\ \ \Omega_j.
\]
We therefore derive from Lemma~\ref{lem:uniformconvex} that
\begin{equation}\label{eq:approximatinghessian}
 D^2(-\log U_j)\ge I\,\ \ \text{in}\ \ \Omega_j.
\end{equation}

To establish a uniform $L^\infty(\Omega_j)$ bound of $U_j$,
we define the eccentricity of $\Omega_j$ by
\[
 \operatorname{ecc}(\Omega_j)
 :=\frac{
 \inf\{\rho>0:\,\exists x\in\Omega_j,\ 
 \Omega_j\subset B_\rho(x)\}
 }{
 \sup\{\rho>0:\,\exists x\in\Omega_j,\ 
 B_\rho(x)\subset\Omega_j\}
 },
 \ \ j\ge1.
\]
It follows from \eqref{eq:domainapproximation} that
\begin{equation}\label{eq:approximation-geometry}
 \operatorname{diam}(\Omega_j)\ge2r,
 \ \ \operatorname{ecc}(\Omega_j)\le\frac Rr,
 \ \ j\ge1.
\end{equation}
Applying \cite[Corollary~6.4]{GalloMosconiSquassina2026},
we then deduce from \eqref{eq:approximation-geometry} that
\[
 \sup_{j\ge1}\norm{U_j}_{L^\infty(\Omega_j)}<\infty.
\]
Since $f$ is continuous on $[0,+\infty)$, we also obtain that
\[
 \sup_{j\ge1}\norm{f(U_j)}_{L^\infty(\Omega_j)}<\infty.
\]
Applying \cite[Lemma~3.4]{GalloMosconiSquassina2026},
we then obtain an exponent $\beta\in(0,1)$
and a constant $C>0$, both independent of $j$, such that
\begin{equation}\label{eq:uniformholder-domains}
 \norm{U_j}_{C^{0,\beta}(\overline{\Omega_j})}\le C
 \ \ \text{for any}\ \ j\ge1.
\end{equation}
Let $\widetilde U_j$ denote the zero extension of $U_j$
to $\overline{B_R}$.
For any $x\in\Omega_j$ and
$y\in\overline{B_R}\setminus\Omega_j$,
choose $z\in[x,y]\cap\partial\Omega_j$.
Since $U_j(z)=\widetilde U_j(y)=0$ and
$|x-z|\le|x-y|$, we deduce from
\eqref{eq:uniformholder-domains} that
\begin{equation}\label{eq:uniformholder-cross-boundary}
 |\widetilde U_j(x)-\widetilde U_j(y)|
 =|U_j(x)-U_j(z)|
 \le C|x-y|^\beta.
\end{equation}
We thus obtain from \eqref{eq:uniformholder-domains}
and \eqref{eq:uniformholder-cross-boundary} that
\begin{equation}\label{eq:uniformholder}
 \norm{\widetilde U_j}_{C^{0,\beta}(\overline{B_R})}\le C
 \ \ \text{for any}\ \ j\ge1.
\end{equation}

Taking $U_j$ as a test function in \eqref{eq:weak} on $\Omega_j$,
we then obtain that
\begin{equation}\label{eq:approxenergy}
\int_{\Omega_j}|\nabla U_j|^2\dd
=\int_{\Omega_j}U_j^2\log U_j^2\dd.
\end{equation}
Since $\sup_j\|U_j\|_{L^\infty(\Omega_j)}<\infty$ and
$\Omega_j\subset B_R$, we derive from \eqref{eq:approxenergy} that
\begin{equation}\label{eq:uniformH1-extensions}
 \sup_{j\ge1}\norm{\widetilde U_j}_{H_0^1(B_R)}<\infty.
\end{equation}
Applying the Arzel\`a--Ascoli theorem and using
the reflexivity of $H_0^1(B_R)$,
we then obtain from \eqref{eq:uniformholder}
and \eqref{eq:uniformH1-extensions} that
after passing to a subsequence of $\{\widetilde U_j\}$,
there exists
$\widetilde U\in C^0(\overline{B_R})\cap H_0^1(B_R)$
such that
\begin{equation}\label{eq:convergence}
 \widetilde U_j\to\widetilde U
 \,\ \ \text{in}\ \ C^0(\overline{B_R});\ \ \
 \widetilde U_j\rightharpoonup\widetilde U
 \,\ \ \text{in}\ \ H_0^1(B_R)
 \ \ \text{as}\ \ j\to\infty.
\end{equation}
For any $x\in B_R\setminus\overline\Omega$,
it follows from \eqref{eq:domainapproximation}
that $x\notin\Omega_j$
for any sufficiently large $j$.
By the continuity of $\widetilde U$, we deduce from
\eqref{eq:convergence} that
\begin{equation}\label{eq:limit-zero-outside}
 \widetilde U=0\,\ \ \text{on}\ \ B_R\setminus\Omega.
\end{equation}
Define
\[
 U:=\widetilde U|_\Omega.
\]
It then follows from \eqref{eq:convergence} that
$U\in H^1(\Omega)\cap C^0(\overline\Omega)$.
Applying \cite[Theorem~9.17]{Brezis2011},
we therefore conclude from \eqref{eq:limit-zero-outside} that
$U\in H_0^1(\Omega)$.
Passing to the limit as $j\to\infty$ in
\eqref{eq:weak} for $U_j$ with any test function
$\zeta\in C_c^\infty(\Omega)$,
we then deduce from \eqref{eq:convergence} that
$U$ satisfies \eqref{eq:weak}.

It remains to prove that $U>0$ in $\Omega$
and that \eqref{eq:referencehessian} holds.
For this purpose, we first prove that
\begin{equation}\label{eq:approximating-nontriviality}
 \norm{U_j}_{L^\infty(\Omega_j)}>1
 \ \ \text{for any}\ \ j\ge1.
\end{equation}
On the contrary, suppose that
$\norm{U_j}_{L^\infty(\Omega_j)}\le1$
for some $j\ge1$.
It follows from \eqref{eq:approxenergy} that
\[
 \int_{\Omega_j}|\nabla U_j|^2\dd
 =\int_{\Omega_j}U_j^2\log U_j^2\dd\le0,
\]
which contradicts the fact that
$U_j\in H_0^1(\Omega_j)\setminus\{0\}$.
This proves \eqref{eq:approximating-nontriviality}.
Since $\widetilde U_j$ is the zero extension of $U_j$
to $B_R$ and $U=\widetilde U|_\Omega$,
we derive from \eqref{eq:convergence},
\eqref{eq:limit-zero-outside}
and \eqref{eq:approximating-nontriviality} that
\[
 \norm{U}_{L^\infty(\Omega)}
 =\norm{\widetilde U}_{L^\infty(B_R)}
 =\lim_{j\to\infty}
 \norm{\widetilde U_j}_{L^\infty(B_R)}
 =\lim_{j\to\infty}
 \norm{U_j}_{L^\infty(\Omega_j)}
 \ge1.
\]
Moreover, since $U_j>0$ in $\Omega_j$,
we obtain from \eqref{eq:convergence} that
$U\ge0$ in $\Omega$.
It then yields from Lemma~\ref{lem:boundary} that
\[
 U\in C^{2,\alpha}(\overline\Omega)\cap C^\infty(\Omega),
 \ \ U>0\,\ \ \text{in}\ \ \Omega.
\]
We further deduce from \eqref{eq:approximatinghessian} that
$-\log U_j-|x|^2/2$ is convex on $\Omega$ for each $j$.
Since $U>0$ in $\Omega$, it follows from
\eqref{eq:convergence} that
\[
 -\log U_j-\frac{|x|^2}{2}
 \to-\log U-\frac{|x|^2}{2}
 \,\ \ \text{in}\ \ C^0_{\mathrm{loc}}(\Omega)
 \ \ \text{as}\ \ j\to\infty.
\]
Thus, $-\log U-|x|^2/2$ is convex and belongs to $C^2(\Omega)$.
This proves \eqref{eq:referencehessian}, which completes
the proof of Lemma~\ref{prop:reference}.
\end{proof}

Define for any positive solution $u$ of \eqref{eq:problem},
\begin{equation}\label{eq:weightedoperator}
A_u\eta:=\Delta\eta+2\nabla\log u\cdot\nabla\eta
=u^{-2}\diver(u^2\nabla\eta)
\,\ \ \text{in}\ \ \Omega,
\ \ \eta\in C^2(\Omega).
\end{equation}

We next strengthen \eqref{eq:referencehessian} by proving that
the positive solution $U$ constructed in Lemma~\ref{prop:reference}
satisfies $D^2(-\log U)>I$ in $\Omega$.

\begin{lemma}\label{lem:strictcurvature}
Suppose $0<\alpha<1$, $\Omega\subset\R^N$ is a bounded connected domain of
class $C^{2,\alpha}$, and $U$ is a positive solution of
\eqref{eq:problem} satisfying $D^2(-\log U)\ge I$.
Then
\begin{equation}\label{eq:stricthessian}
D^2(-\log U)>I\,\ \ \text{in}\ \ \Omega.
\end{equation}
\end{lemma}

\begin{proof}
Set
\[
 S:=D^2W-I\ge0\,\ \ \text{in}\ \ \Omega,
\]
where $W=-\log U$.
It follows from \eqref{eq:weightedoperator} that
\[
 A_U\eta=\Delta\eta-2\nabla W\cdot\nabla\eta
 \,\ \ \text{in}\ \ \Omega,
 \ \ \eta\in C^2(\Omega).
\]
Fix a unit vector $e\in\R^N$ and set
\[
g(x):=e^{\mathsf T}S(x)e\ge0,\ \ x\in\Omega.
\]
Since $U>0$ in $\Omega$, we deduce from \eqref{eq:problem}
that \eqref{eq:Wequation} holds.
Differentiating \eqref{eq:Wequation} twice in the direction $e$,
we then obtain that
\begin{equation}\label{eq:strict-g-equation}
 A_Ug=2g+2|Se|^2
 \,\ \ \text{in}\ \ \Omega.
\end{equation}
Define the operator norm of $S(x)$ by
\[
 \|S(x)\|_{\mathrm{op}}
 :=\max_{\substack{\xi\in\R^N\\|\xi|=1}}|S(x)\xi|,
 \ \ x\in\Omega.
\]
Since $S\ge0$, we have
$S^2\le\|S\|_{\mathrm{op}}S$ in $\Omega$, and hence
\[
 |Se|^2=\langle S^2e,e\rangle
 \le\|S\|_{\mathrm{op}}\langle Se,e\rangle
 =\|S\|_{\mathrm{op}}g
 \,\ \ \text{in}\ \ \Omega.
\]
It then follows from \eqref{eq:strict-g-equation} that
\begin{equation}\label{eq:strictscalar}
 \bigl(A_U-2-2\|S\|_{\mathrm{op}}\bigr)g
 =2|Se|^2-2\|S\|_{\mathrm{op}}g\le0
 \,\ \ \text{in}\ \ \Omega.
\end{equation}
On the contrary, suppose that $g(x_1)=0$ for some $x_1\in\Omega$.
Since $\Omega$ is connected,
$\nabla W,S\in L^\infty_{\mathrm{loc}}(\Omega)$ and
$-2-2\|S\|_{\mathrm{op}}\le0$ in $\Omega$,
applying the strong minimum principle,
we then obtain from \eqref{eq:strictscalar} that
\[
 g\equiv0\,\ \ \text{in}\ \ \Omega.
\]
Thus, $W_{ee}=1$ in $\Omega$.
Fix $x_0\in\Omega$ and let $(t_-,t_+)$ be the maximal
open interval containing $t=0$ such that
\[
 x_0+te\in\Omega,
 \ \ t\in(t_-,t_+).
\]
Since $\Omega$ is bounded, we have
\[
-\infty<t_-<0<t_+<+\infty.
\]
Integrating the equation $W_{ee}=1$ along
$\{x_0+te:\,t\in(t_-,t_+)\}$, we then obtain that
\begin{equation}\label{eq:W-line}
 W(x_0+te)=W(x_0)+t\,\partial_eW(x_0)+\frac{t^2}{2},
 \ \ t\in(t_-,t_+).
\end{equation}
Since $x_0+t_+e\in\partial\Omega$ and
$U=0$ on $\partial\Omega$,
we deduce from Lemma~\ref{lem:boundary} that
\[
 U(x_0+te)\to0
 \ \ \text{as}\ \ t\nearrow t_+.
\]
This then implies that
\[
 W(x_0+te)=-\log U(x_0+te)\to+\infty
 \ \ \text{as}\ \ t\nearrow t_+, 
\]
which however contradicts \eqref{eq:W-line},
since $t_+<+\infty$.
Thus
\[
 e^{\mathsf T}S(x)e>0,
 \ \ x\in\Omega,\ \ e\in\R^N,\ \ |e|=1.
\]
This proves \eqref{eq:stricthessian}, which completes the proof
of Lemma~\ref{lem:strictcurvature}.
\end{proof}

To prove the uniqueness of positive solutions for
\eqref{eq:problem} on a bounded convex domain
$\Omega\subset\R^N$ of class $C^{2,\alpha}$,
we consider two positive solutions $U,V$ of
\eqref{eq:problem} and define
\begin{equation}\label{eq:comparison-log}
 h:=\log(V/U)\,\ \ \text{in}\ \ \Omega.
\end{equation}
We first establish the following estimates for the gradient
and Hessian of $h$ near $\partial\Omega$.

\begin{lemma}\label{lem:quotients}
Suppose that $0<\alpha<1$, $\Omega$ is a bounded connected
$C^{2,\alpha}$ domain,
$U,V\in H_0^1(\Omega)$ are positive solutions of
\eqref{eq:weak}, and $h$, $d$
are defined by \eqref{eq:comparison-log}
and \eqref{eq:boundarydistance}, respectively.
Then $h\in C^{1,\alpha}(\overline\Omega)\cap C^\infty(\Omega)$,
and there exists $C>0$, depending on $U,V$ and $\Omega$, such that
\begin{equation}\label{eq:quotientbounds}
 |\nabla h|\le C,
 \ \ |D^2h|\le\frac C d
 \,\ \ \text{in}\ \ \Omega.
\end{equation}
More generally, if $\phi\in C^{2,\alpha}(\overline\Omega)$
satisfies $\phi=0$ on $\partial\Omega$, then
$\phi/U\in C^{1,\alpha}(\overline\Omega)$ and
\begin{equation}\label{eq:linearquotient}
 \left|\frac{\phi}{U}\right|
 +\left|\nabla\left(\frac{\phi}{U}\right)\right|\le C,
 \ \ \left|D^2\left(\frac{\phi}{U}\right)\right|\le\frac C d
 \,\ \ \text{in}\ \ \Omega,
\end{equation}
where $C>0$ may depend on $U,\phi$ and $\Omega$.
\end{lemma}

\begin{proof}
Set
\[
 \psi:=\frac{\phi}{U}\,\ \ \text{in}\ \ \Omega.
\]
Applying Lemma~\ref{lem:boundary},
we then deduce from \eqref{eq:division} that
there exists $\delta>0$ such that $U/d$ and $\phi/d$
can be extended to $C^{1,\alpha}$ functions on
$\{x\in\overline\Omega:\,d(x)\le\delta\}$, and
\[
 \frac Ud>0
 \,\ \ \text{on}\ \ \{x\in\overline\Omega:\,d(x)\le\delta\}.
\]
Since $\phi,U\in C^{2,\alpha}(\overline\Omega)$ and
$U>0$ in $\Omega$, we have
\[
 \psi\in C^{2,\alpha}_{\mathrm{loc}}(\Omega).
\]
Together with the compactness of $\overline\Omega$,
we obtain that
\[
 \psi=\frac{\phi/d}{U/d}
 \in C^{1,\alpha}(\overline\Omega).
\]
Differentiating the identity $\phi=U\psi$ twice,
we then obtain that
\begin{equation}\label{eq:quotient-hessian}
 U D^2\psi
 =D^2\phi-\psi D^2U
 -\nabla U\otimes\nabla\psi-\nabla\psi\otimes\nabla U
 \,\ \ \text{in}\ \ \Omega.
\end{equation}
Since $\phi,U\in C^{2,\alpha}(\overline\Omega)$ and
$\psi\in C^{1,\alpha}(\overline\Omega)$,
we derive from \eqref{eq:distance}
and \eqref{eq:quotient-hessian} that
\[
 |\psi|+|\nabla\psi|\le C,
 \ \ |D^2\psi|\le\frac C d
 \,\ \ \text{in}\ \ \Omega,
\]
where $C>0$ depends on $U,\phi$ and $\Omega$.
This proves that $\phi/U\in C^{1,\alpha}(\overline\Omega)$
and \eqref{eq:linearquotient} holds.

For $\phi=V$, we obtain from \eqref{eq:distance} that
there exists $c>0$ such that
\[
 \psi=\frac VU\ge c\,\ \ \text{in}\ \ \Omega.
\]
Since $\psi\ge c>0$ in $\Omega$ and
$\psi\in C^{1,\alpha}(\overline\Omega)$,
we deduce from Lemma~\ref{lem:boundary} that
\[
 h=\log\psi
 \in C^{1,\alpha}(\overline\Omega)\cap C^\infty(\Omega).
\]
We calculate that
\begin{equation}\label{eq:log-quotient-derivatives}
 \nabla h=\frac{\nabla\psi}{\psi},
 \ \ D^2h=\frac{D^2\psi}{\psi}
 -\frac{\nabla\psi\otimes\nabla\psi}{\psi^2}
 \,\ \ \text{in}\ \ \Omega.
\end{equation}
Since $\psi\ge c>0$ in $\Omega$ and $\Omega$ is bounded,
we deduce from \eqref{eq:linearquotient}
and \eqref{eq:log-quotient-derivatives} that
\[
 |\nabla h|\le C,
 \ \ |D^2h|\le\frac C d
 \,\ \ \text{in}\ \ \Omega.
\]
This proves that
$h\in C^{1,\alpha}(\overline\Omega)\cap C^\infty(\Omega)$
and \eqref{eq:quotientbounds} holds,
which completes the proof of Lemma~\ref{lem:quotients}.
\end{proof}

We now prove Proposition~\ref{thm:bounded}.

\begin{proof}[Proof of Proposition~\ref{thm:bounded}]
It follows from Lemma~\ref{prop:reference} that
\eqref{eq:problem} has a positive solution $U$
satisfying \eqref{eq:referencehessian}.
We then deduce from Lemma~\ref{lem:strictcurvature} that
\eqref{eq:boundedcurvature} holds.
This proves the existence of a positive solution $U$
for \eqref{eq:problem} satisfying \eqref{eq:boundedcurvature}.

Suppose $V$ is a positive solution of \eqref{eq:problem}.
It follows from Lemma~\ref{lem:boundary} that
\[
 V\in C^\infty(\Omega).
\]
To prove the uniqueness of positive solutions for
\eqref{eq:problem}, we first establish the following
weighted integral identity:
\begin{equation}\label{eq:nonlinearidentity}
 \int_\Omega V^2
 \left\{|D^2h|^2+
 2(D^2W-I)(\nabla h,\nabla h)\right\}\dd=0,
\end{equation}
where $W=-\log U$ and $h$ is defined by
\eqref{eq:comparison-log}.
Since $U,V$ are positive solutions of \eqref{eq:problem}
and $V=Ue^h$, we derive from \eqref{eq:weightedoperator} that
\begin{equation}\label{eq:hequation}
A_Uh=-|\nabla h|^2-2h\,\ \ \text{in}\ \ \Omega.
\end{equation}
For any $\eta\in C^\infty(\Omega)$, we calculate that
\begin{equation}\label{eq:bochner}
\frac12 A_U|\nabla\eta|^2
=|D^2\eta|^2+\nabla\eta\cdot\nabla(A_U\eta)
+2D^2W(\nabla\eta,\nabla\eta)
\,\ \ \text{in}\ \ \Omega.
\end{equation}
Applying \eqref{eq:bochner} to $h$, we then deduce from
\eqref{eq:hequation} that
\begin{equation}\label{eq:bochner-h}
\frac12 A_U|\nabla h|^2
=|D^2h|^2-\nabla h\cdot\nabla|\nabla h|^2
-2|\nabla h|^2+2D^2W(\nabla h,\nabla h)
\,\ \ \text{in}\ \ \Omega.
\end{equation}
Note from \eqref{eq:weightedoperator} and
\eqref{eq:comparison-log} that
$A_V=A_U+2\nabla h\cdot\nabla$ in $\Omega$.
It then follows from \eqref{eq:bochner-h} that
\begin{equation}\label{eq:nonlinearpointwise}
\frac12 A_V|\nabla h|^2
=|D^2h|^2+2(D^2W-I)(\nabla h,\nabla h)
\,\ \ \text{in}\ \ \Omega.
\end{equation}

To prove \eqref{eq:nonlinearidentity}, define
\begin{equation}\label{eq:interior-domain}
 \Omega_\varepsilon:=\{x\in\Omega:\,d(x)>\varepsilon\},
 \ \ \varepsilon>0,
\end{equation}
where $d$ is defined by \eqref{eq:boundarydistance}.
Since $\partial\Omega$ is of class $C^{2,\alpha}$ and compact,
we choose $\varepsilon_0>0$ such that $\partial\Omega_\varepsilon$
is of class $C^{2,\alpha}$ for any $0<\varepsilon<\varepsilon_0$ and
\begin{equation}\label{eq:interior-boundary-area}
 \sup_{0<\varepsilon<\varepsilon_0}
 |\partial\Omega_\varepsilon|<\infty.
\end{equation}
Multiplying \eqref{eq:nonlinearpointwise} by $V^2$ and
integrating over $\Omega_\varepsilon$ for any
$0<\varepsilon<\varepsilon_0$, we then obtain from
\eqref{eq:weightedoperator} that
\begin{equation}\label{eq:nonlinearflux}
 \int_{\Omega_\varepsilon}V^2
 \left\{|D^2h|^2+
 2(D^2W-I)(\nabla h,\nabla h)\right\}\dd
 =\frac12\int_{\partial\Omega_\varepsilon}
 V^2\partial_{\nu_\varepsilon}|\nabla h|^2\ds,
\end{equation}
where $\nu_\varepsilon$ is the exterior unit normal to
$\partial\Omega_\varepsilon$.
When $N=1$, the boundary integral in
\eqref{eq:nonlinearflux} is a sum over the two endpoints
of $\Omega_\varepsilon$.
Since $d=\varepsilon$ on $\partial\Omega_\varepsilon$,
we derive from \eqref{eq:distance} and \eqref{eq:quotientbounds} that
\begin{equation}\label{eq:fluxbound}
V^2\left|\partial_{\nu_\varepsilon}|\nabla h|^2\right|
\le2V^2|D^2h|\,|\nabla h|
\le C\varepsilon
\,\ \ \text{on}\ \ \partial\Omega_\varepsilon,
\end{equation}
where $C>0$ is independent of $\varepsilon$.
It follows from \eqref{eq:interior-boundary-area} and
\eqref{eq:fluxbound} that
\begin{equation}\label{eq:nonlinearfluxlimit}
 \left|\int_{\partial\Omega_\varepsilon}
 V^2\partial_{\nu_\varepsilon}|\nabla h|^2\ds\right|
 \le C\varepsilon|\partial\Omega_\varepsilon|\to0
 \ \ \text{as}\ \ \varepsilon\searrow0.
\end{equation}
Since $D^2W>I$ in $\Omega$, applying the monotone convergence
theorem, we then deduce from \eqref{eq:nonlinearflux} and
\eqref{eq:nonlinearfluxlimit} that \eqref{eq:nonlinearidentity} holds.

Since $V>0$ and $D^2W>I$ in $\Omega$,
we conclude from \eqref{eq:nonlinearidentity} that
\[
 \nabla h=0\,\ \ \text{in}\ \ \Omega.
\]
It follows from \eqref{eq:comparison-log} and \eqref{eq:hequation} that
\[
 h=0,\ \ V=U\,\ \ \text{in}\ \ \Omega.
\]
This proves the uniqueness of positive solutions for
\eqref{eq:problem}, which completes the proof of
Proposition~\ref{thm:bounded}.
\end{proof}

\section{Classification of positive solutions}
\label{sec:classification}

The purpose of this section is to complete the proof of
Theorem~\ref{thm:classification} and 
Corollary~\ref{cor:variational}.
We shall use a boundary integral identity to derive
the product decomposition in \eqref{eq:domainclassification}
and a cutoff argument to prove \eqref{eq:cylinderprofile}
and \eqref{eq:wholegaussians}.

We first establish the following integrability result
for positive solutions of \eqref{eq:problem}.

\begin{lemma}\label{lem:entropy}
Suppose $D\subset\R^n$ is open, $n\ge1$, and $u\in H_0^1(D)$ is
a positive solution of \eqref{eq:weak} on $D$.
Then
\begin{equation}\label{eq:entropyintegrability}
\int_D u^2|\log u^2|\dd<\infty,
\end{equation}
and
\begin{equation}\label{eq:nehariidentity}
\int_D|\nabla u|^2\dd=\int_Du^2\log u^2\dd.
\end{equation}
\end{lemma}

\begin{proof}
By the Sobolev embedding
$H_0^1(D)\hookrightarrow L^p(D)$ and the inequality
$s^2\log^+s^2\le C_ps^p$ for any $s\ge0$,
we obtain that
\[
 \int_Du^2\log^+u^2\dd
 \le C_p\int_Du^p\dd<\infty,
 \ \ p\in(2,2^*),
\]
where 
$C_p>0$ depends only on $p$.
Define
\[
 \log^-s:=\max\{-\log s,0\},
 \ \ s>0.
\]
We next prove that
\[
 \int_Du^2\log^-u^2\dd<\infty.
\]
Fix a radial $\chi\in C_c^\infty(\R^n)$ such that $0\le\chi\le1$,
$\chi=1$ on $B_1$, and $\chi=0$ outside $B_2$, and set
\begin{equation}\label{eq:cutoff-family}
 \chi_R(z):=\chi(z/R),\ \ z\in\R^n,\ \ R\ge1.
\end{equation}
Then $|\nabla\chi_R|\le C/R$ for some $C>0$ independent of $R$.
Since $\operatorname{supp}\chi_R\subset\overline{B_{2R}}$,
$f(u)\in L^{p/(p-1)}(D\cap B_{2R})$
and $C_c^\infty(D)$ is dense in $H_0^1(D)$,
we may take $\zeta=u\chi_R^2$ in \eqref{eq:weak}
and then obtain that
\begin{equation}\label{eq:entropycutoff}
 \int_D\chi_R^2|\nabla u|^2\dd
 +2\int_D\chi_Ru\nabla u\cdot\nabla\chi_R\dd
 =\int_D\chi_R^2u^2\log u^2\dd.
\end{equation}
Moreover, the Cauchy--Schwarz inequality yields that
\begin{equation}\label{eq:entropy-mixed-limit}
 \left|\int_D\chi_Ru\nabla u\cdot\nabla\chi_R\dd\right|
 \le\frac CR\norm{u}_{L^2(D)}\norm{\nabla u}_{L^2(D)}
 \longrightarrow0
 \ \ \text{as}\ \ R\to\infty,
\end{equation}
where $C$ depends only on $\chi$ and is independent of $R\ge1$.
Since $u^2\log^+u^2\in L^1(D)$, we derive from
\eqref{eq:entropycutoff} and \eqref{eq:entropy-mixed-limit} that
\begin{equation}\label{eq:negative-entropy-bound}
 \sup_{R\ge1}\int_D\chi_R^2u^2\log^-u^2\dd<\infty.
\end{equation}
Applying Fatou's lemma to $\chi_R^2u^2\log^-u^2$
as $R\to\infty$, we then obtain from
\eqref{eq:negative-entropy-bound} that
\[
 \int_Du^2\log^-u^2\dd
 \le\liminf_{R\to\infty}
 \int_D\chi_R^2u^2\log^-u^2\dd<\infty.
\]
This proves \eqref{eq:entropyintegrability}.

Setting $R\to\infty$ in \eqref{eq:entropycutoff}
and applying the dominated convergence theorem,
we then deduce from \eqref{eq:entropyintegrability}
and \eqref{eq:entropy-mixed-limit} that
\[
 \int_D|\nabla u|^2\dd
 =\int_Du^2\log u^2\dd.
\]
This proves \eqref{eq:nehariidentity}, which completes
the proof of Lemma~\ref{lem:entropy}.
\end{proof}

We first prove the necessity of the domain condition
in Theorem~\ref{thm:classification}.

\begin{proposition}\label{prop:domaingeometry}
Suppose $N\ge1$, $0<\alpha<1$, and $\Omega\subset\R^N$
is a convex domain with locally $C^{2,\alpha}$ boundary.
If there exists a positive solution $u\in H_0^1(\Omega)$
of \eqref{eq:weak}, then either $\Omega=\R^N$
or there exist an integer $k\in\{0,\ldots,N-1\}$
and a bounded convex domain $\omega\subset\R^{N-k}$
of class $C^{2,\alpha}$ such that, after an orthogonal
change of coordinates,
\begin{equation}\label{eq:domainproduct}
 \Omega=\omega\times\R^k;
 \ \ \mathcal L(\Omega)=\{0\}\times\R^k.
\end{equation}
\end{proposition}

\begin{proof}
It suffices to consider the case $\Omega\ne\R^N$.
Set
\[
 L:=\mathcal L(\Omega),\ \ \omega:=\Omega\cap L^\perp,
 \ \ K:=\overline\Omega,
\]
where $\mathcal L(\Omega)$ is the translation space defined in
\eqref{eq:translationspace}.
It follows from \eqref{eq:translationspace} that $\Omega+L=\Omega$.
Since $\R^N=L^\perp\oplus L$, we obtain that
\begin{equation}\label{eq:domain-linear-decomposition}
 \Omega=\omega+L,\ \ K=\overline\omega+L.
\end{equation}
To prove that $\omega$ is bounded, we define
the recession cone of $K$ by
\begin{equation}\label{eq:recession-cone}
 \operatorname{Rec}(K)
 :=\{e\in\R^N:\,K+te\subset K,
 \ \ \forall\,t\ge0\}.
\end{equation}
We first show that
\begin{equation}\label{eq:recession-lineality}
 \operatorname{Rec}(K)=L.
\end{equation}
It follows from \eqref{eq:translationspace} and
\eqref{eq:recession-cone} that $L\subset\operatorname{Rec}(K)$.

It remains to prove that $\operatorname{Rec}(K)\subset L$.
Fix $e\in\operatorname{Rec}(K)$ and let $\chi_R$
be the radial cutoff function as in
\eqref{eq:cutoff-family} for $n=N$.
Note from Lemma~\ref{lem:boundary} that
\[
 u\in C^{2,\alpha}_{\mathrm{loc}}(\overline\Omega);
 \ \ \partial_\nu u<0\,\ \ \text{on}\ \ \partial\Omega,
\]
where $\nu$ is the exterior unit normal to $\partial\Omega$.
Define
\[
 F(s):=\frac12s^2\log s^2-\frac12s^2,
 \ \ s>0;
 \ \ F(0):=0.
\]
Since $u\in H_0^1(\Omega)$, we also deduce from
Lemma~\ref{lem:entropy} that $F(u)\in L^1(\Omega)$.
Multiplying the equation in \eqref{eq:problem} by
$\chi_R e\cdot\nabla u$ and
integrating by parts, we then obtain that
\begin{align}
\frac12\int_{\partial\Omega}
\chi_R(\partial_\nu u)^2(e\cdot\nu)\ds
={}&\int_\Omega(e\cdot\nabla u)
               (\nabla\chi_R\cdot\nabla u)\dd\nonumber\\
&-\int_\Omega
\left(\frac12|\nabla u|^2-F(u)\right)
e\cdot\nabla\chi_R\dd.
\label{eq:translationidentity}
\end{align}
It follows from \eqref{eq:cutoff-family} that
\[
 \chi_R=0
 \,\ \ \text{on}\ \ \R^N\setminus B_{2R}.
\]
Noting that $u\in H_0^1(\Omega)$ and $F(0)=0$,
we then obtain from Lemma~\ref{lem:boundary} that
\[
 u=F(u)=0,\ \ \nabla u=(\partial_\nu u)\nu
 \,\ \ \text{on}\ \ \partial\Omega.
\]
Since $|\nabla u|^2+|F(u)|\in L^1(\Omega)$,
we derive from \eqref{eq:cutoff-family} and
\eqref{eq:translationidentity} that
\begin{equation}\label{eq:translation-boundary-limit}
 \begin{aligned}
 \frac12\left|
 \int_{\partial\Omega}
 \chi_R(\partial_\nu u)^2(e\cdot\nu)\ds
 \right|
 &\le\frac{C|e|}{R}
 \int_{\Omega\cap(B_{2R}\setminus B_R)}
 \bigl(|\nabla u|^2+|F(u)|\bigr)\dd\\
 &\to0
 \ \ \text{as}\ \ R\to\infty,
 \end{aligned}
\end{equation}
where $C>0$ is independent of $R\ge1$.

Since $K$ is closed and convex and $\partial\Omega$
is of class $C^{2,\alpha}$, we deduce from
\cite[Corollary~1.3.5]{Schneider2014} that
\begin{equation}\label{eq:supporting-halfspaces}
 K=\bigcap_{y\in\partial\Omega}
 \{z\in\R^N:\,(z-y)\cdot\nu(y)\le0\}.
\end{equation}
Since $e\in\operatorname{Rec}(K)$, we derive from
\eqref{eq:recession-cone} and
\eqref{eq:supporting-halfspaces} that
\begin{equation}\label{eq:recession-normal-sign}
 y+e\in K,\ \ e\cdot\nu(y)\le0,
 \ \ y\in\partial\Omega.
\end{equation}
Applying Fatou's lemma, we then obtain from
\eqref{eq:cutoff-family},
\eqref{eq:translation-boundary-limit} and
\eqref{eq:recession-normal-sign} that
\begin{equation}\label{eq:recession-boundary-integral}
 \int_{\partial\Omega}
 (\partial_\nu u)^2(-e\cdot\nu)\ds=0.
\end{equation}
Since $\partial_\nu u<0$ on $\partial\Omega$ and
$\partial_\nu u,\nu$ are continuous on $\partial\Omega$,
we conclude from \eqref{eq:recession-normal-sign} and
\eqref{eq:recession-boundary-integral} that
\begin{equation}\label{eq:recession-normal-zero}
 e\cdot\nu=0\,\ \ \text{on}\ \ \partial\Omega.
\end{equation}
It then follows from \eqref{eq:supporting-halfspaces}
and \eqref{eq:recession-normal-zero} that
\begin{equation}\label{eq:closure-translation}
 K+te=K,\ \ \forall\,t\in\R.
\end{equation}
Taking the interiors of both sides of
\eqref{eq:closure-translation}, we then obtain that
\[
 \Omega+te
 =\operatorname{int}(K+te)
 =\operatorname{int}K
 =\Omega,\ \ \forall\,t\in\R,
\]
and hence $e\in L$.
This proves \eqref{eq:recession-lineality}.

We now prove that $\omega$ is bounded.
On the contrary, suppose that $\omega$ is unbounded.
Choose $z_0\in\omega$ and $z_j\in\overline\omega$ such that
\begin{equation}\label{eq:recession-radius-limit}
 r_j:=|z_j-z_0|\to\infty
 \ \ \text{as}\ \ j\to\infty.
\end{equation}
Passing to a subsequence of $\{(z_j-z_0)/r_j\}$,
we then obtain that
\begin{equation}\label{eq:recession-direction-limit}
 \frac{z_j-z_0}{r_j}\to e
 \ \ \text{as}\ \ j\to\infty,
 \ \ e\in L^\perp,\ \ |e|=1.
\end{equation}
For any fixed $z\in\overline\omega$ and $t\ge0$,
we obtain from \eqref{eq:recession-radius-limit} that
 for any sufficiently large $j$,
\[
 0\le t/r_j\le1. 
 \]
Since $\overline\omega$ is convex and closed,
we deduce from \eqref{eq:recession-radius-limit}
and \eqref{eq:recession-direction-limit} that
\[
 z+te=\lim_{j\to\infty}
 \Bigl\{\Bigl(1-\frac t{r_j}\Bigr)z
 +\frac t{r_j}z_j\Bigr\}\in\overline\omega,
\]
and hence $e\in\operatorname{Rec}(\overline\omega)$.
It then follows from \eqref{eq:domain-linear-decomposition}
and \eqref{eq:recession-lineality} that
\[
e\in\operatorname{Rec}(K)\cap L^\perp=\{0\},
\]
which contradicts the fact that $|e|=1$.
Thus, $\omega$ is bounded.

It follows from \eqref{eq:recession-lineality}
and \eqref{eq:recession-normal-zero} that
\[
 \nu(y)\in L^\perp,\ \ y\in\partial\Omega.
\]
For any $y\in\partial\Omega\cap L^\perp$,
choose a neighborhood $\mathcal U$ of $y$
and $\rho\in C^{2,\alpha}(\mathcal U)$ such that
\[
 \Omega\cap\mathcal U
 =\{x\in\mathcal U:\,\rho(x)<0\},
 \ \ \rho(y)=0,\ \ \nabla\rho(y)=\nu(y).
\]
We thus obtain that
\[
 \omega\cap\mathcal U
 =\{x\in\mathcal U\cap L^\perp:\,\rho(x)<0\},
 \ \ \partial_{\nu(y)}\rho(y)=1.
\]
Since $\nu(y)\in L^\perp$,
applying the implicit function theorem to
$\rho|_{\mathcal U\cap L^\perp}$,
we then obtain that $\partial\omega$ is of class
$C^{2,\alpha}$ in $L^\perp$.
Since $\Omega\ne\R^N$, we have $k:=\dim L<N$.
Choose orthonormal coordinates such that
\[
 L=\{0\}\times\R^k.
\]
We then deduce from \eqref{eq:domain-linear-decomposition}
that \eqref{eq:domainproduct} holds,
which completes the proof of
Proposition~\ref{prop:domaingeometry}.
\end{proof}

We next establish the following representation formulas
for positive solutions of \eqref{eq:problem}
on $\omega\times\R^k$ and $\R^k$.
Recall from \eqref{eq:gaussian-functions} that
the Gaussian functions $G_{k,a}$ are given by
\[
 G_{k,a}(y)=\exp\Bigl(\frac{k-|y-a|^2}{2}\Bigr),
 \ \ y,a\in\R^k,\ \ k\ge1.
\]

\begin{lemma}\label{lem:gaussianfactorization}
Suppose that $k\ge1$, $0<\alpha<1$, and either
$D=\R^k$ or $D=\omega\times\R^k$, where
$\omega\subset\R^m$ is a bounded connected
domain of class $C^{2,\alpha}$ and $m\ge1$. 
Let $v\in H_0^1(D)$ be a positive solution of
\eqref{eq:weak} on $D$.
If $D=\omega\times\R^k$, then there exist $a\in\R^k$
and a positive solution $U\in H_0^1(\omega)$ of
\eqref{eq:weak} on $\omega$ such that
\begin{equation}\label{eq:gaussianfactorization}
 v(x,y)=U(x)G_{k,a}(y)
 \,\ \ \text{in}\ \ \omega\times\R^k.
\end{equation}
If $D=\R^k$, then for some $a\in\R^k$,
\begin{equation}\label{eq:wholegaussian}
 v(y)=G_{k,a}(y)
 \,\ \ \text{in}\ \ \R^k.
\end{equation}
In both cases, $a$ is uniquely determined by $v$.
\end{lemma}

\begin{proof}
We first prove that there exist constants
$a_1,\ldots,a_k\in\R$ such that
\begin{equation}\label{eq:axial-constants}
 \partial_{y_j}\log v+y_j=a_j
 \,\ \ \text{in}\ \ D,
 \ \ j=1,\ldots,k.
\end{equation}
We denote points of $D$ by $z=(x,y)$ when
$D=\omega\times\R^k$, and by $z=y$ when $D=\R^k$.
Here $\nabla=\nabla_z$ and $\Delta=\Delta_z$.
It follows from Lemma~\ref{lem:boundary} that
\[
 v\in C^{2,\alpha}_{\mathrm{loc}}(\overline D)
 \cap C^\infty(D).
\]
Define
\begin{equation}\label{eq:axial-functions}
 \phi_j:=\partial_{y_j}v,
 \ \ h_j:=\frac{\phi_j}{v}+y_j
 \,\ \ \text{in}\ \ D,
 \ \ j=1,\ldots,k.
\end{equation}
Differentiating \eqref{eq:problem} with respect to $y_j$,
we then obtain that
\begin{equation}\label{eq:axialderivative}
 -\Delta\phi_j=(\log v^2+2)\phi_j
 \,\ \ \text{in}\ \ D.
\end{equation}
We derive from \eqref{eq:problem},
\eqref{eq:axial-functions} and \eqref{eq:axialderivative} that
\begin{equation}\label{eq:axialharmonic}
 \diver(v^2\nabla h_j)
 =v\Delta(\phi_j+y_jv)-(\phi_j+y_jv)\Delta v
 =0
 \,\ \ \text{in}\ \ D.
\end{equation}

To prove \eqref{eq:axial-constants}, we use a cutoff
argument similar to that of Berestycki, Caffarelli
and Nirenberg
\cite[pp.~90--92]{BerestyckiCaffarelliNirenberg1997}.
Let $\chi_R(y)$ be the cutoff function defined in
\eqref{eq:cutoff-family} for $n=k$.
For $D=\omega\times\R^k$, define
\[
 d_\omega(x):=\dist(x,\partial\omega),
 \ \ x\in\omega.
\]
Choose $\eta_\delta\in C_c^1(\omega)$
for sufficiently small $\delta>0$ such that
\begin{equation}\label{eq:axial-boundary-cutoff}
 \begin{gathered}
 0\le\eta_\delta\le1,
 \ \ |\nabla\eta_\delta|\le C/\delta
 \,\ \ \text{in}\ \ \omega,\\
 \eta_\delta=0
 \,\ \ \text{on}\ \ \{x\in\omega:\,d_\omega(x)\le\delta\},
 \ \ \eta_\delta=1
 \,\ \ \text{on}\ \ \{x\in\omega:\,d_\omega(x)\ge2\delta\},
 \end{gathered}
\end{equation}
where $C>0$ is independent of $\delta$.
Since $v=0$ on $\partial\omega\times\R^k$
and the $y_j$ direction is tangent to this boundary,
we have
\[
 \phi_j=0
 \,\ \ \text{on}\ \ \partial\omega\times\R^k.
\]
By the local $C^1$ regularity of $v$ and $\phi_j$
on $\overline D$, we obtain that
for any fixed $R\ge1$,
\begin{equation}\label{eq:axial-boundary-bound}
 v^2h_j^2=|\phi_j+y_jv|^2\le C_Rd_\omega(x)^2
 \,\ \ \text{in}\ \ \omega\times B_{2R}^k,
\end{equation}
where $B_{2R}^k:=\{y\in\R^k:\,|y|<2R\}$
and $C_R>0$ is independent of $\delta$.

Multiplying \eqref{eq:axialharmonic} by
$\chi_R^2\eta_\delta^2h_j$, integrating by parts over $D$
and applying Young's inequality, we then obtain that
\begin{equation}\label{eq:axial-cutoff-estimate}
 \begin{aligned}
 \int_D\chi_R^2\eta_\delta^2v^2|\nabla h_j|^2\,dz
 \le4\int_D\eta_\delta^2v^2h_j^2
 |\nabla\chi_R|^2\,dz
+4\int_D\chi_R^2v^2h_j^2
 |\nabla\eta_\delta|^2\,dz.
 \end{aligned}
\end{equation}
Since $\omega$ is bounded and has $C^{2,\alpha}$ boundary,
we obtain that for any sufficiently small $\delta>0$,
\begin{equation}\label{eq:axial-boundary-layer-volume}
 |\{x\in\omega:\,d_\omega(x)<2\delta\}|\le C\delta, 
\end{equation}
where $C>0$ is independent of $\delta$.
We therefore derive from \eqref{eq:axial-boundary-cutoff},
\eqref{eq:axial-boundary-bound}
and \eqref{eq:axial-boundary-layer-volume} that
\begin{equation}\label{eq:axial-boundary-error}
 \begin{aligned}
 \int_D\chi_R^2v^2h_j^2|\nabla\eta_\delta|^2\,dz
 \le\frac{C_R}{\delta^2}
 \int_{\{x\in\omega:\,d_\omega(x)<2\delta\}\times B_{2R}^k}
 d_\omega(x)^2\,dx\,dy
 \le C_R\delta,
 \end{aligned}
\end{equation}
where $C_R>0$ is independent of sufficiently small
$\delta>0$.
Since $0\le\eta_\delta\le1$ and
$\eta_\delta\to1$ pointwise in $\omega$ as $\delta\searrow0$,
we apply Fatou's lemma to \eqref{eq:axial-cutoff-estimate}
with $R\ge1$ fixed and deduce from
\eqref{eq:axial-boundary-error} that
\begin{equation}\label{eq:axialcaccioppoli}
 \int_D\chi_R^2v^2|\nabla h_j|^2\,dz
 \le4\int_Dv^2h_j^2|\nabla\chi_R|^2\,dz.
\end{equation}
For $D=\R^k$, we multiply \eqref{eq:axialharmonic}
by $\chi_R^2h_j$ and integrate by parts over $\R^k$.
It then follows from Young's inequality that
\eqref{eq:axialcaccioppoli} also holds.

Note from \eqref{eq:axial-functions} that
\begin{equation}\label{eq:axial-annulus-bound}
 v^2h_j^2=|\phi_j+y_jv|^2
 \le2|\phi_j|^2+8R^2v^2
 \,\ \ \text{in}\ \ D\cap\{R<|y|<2R\}.
\end{equation}
It follows from \eqref{eq:cutoff-family},
\eqref{eq:axialcaccioppoli}
and \eqref{eq:axial-annulus-bound} that
\begin{equation}\label{eq:axialtail}
 \begin{aligned}
 \int_D\chi_R^2v^2|\nabla h_j|^2\,dz
 &\le\frac{C}{R^2}
 \int_{D\cap\{R<|y|<2R\}}|\partial_{y_j}v|^2\,dz
 +C\int_{D\cap\{R<|y|<2R\}}v^2\,dz,
 \end{aligned}
\end{equation}
where $C>0$ is independent of $R\ge1$.
Since $v\in H^1(D)$, applying Fatou's lemma to
$\chi_R^2v^2|\nabla h_j|^2$ as $R\to\infty$, 
we then conclude from \eqref{eq:axialtail} that
\[
 \int_Dv^2|\nabla h_j|^2\,dz=0.
\]
By the positivity of $v$ and the continuity of
$\nabla h_j$ in $D$, we obtain that
\[
 \nabla h_j=0
 \,\ \ \text{in}\ \ D.
\]
Since $D$ is connected, we have
\[
 h_j=a_j
 \,\ \ \text{in}\ \ D,
 \ \ j=1,\ldots,k,
\]
where $a_1,\ldots,a_k\in\R$ are constants.
This proves \eqref{eq:axial-constants}.

Integrating \eqref{eq:axial-constants} with respect to $y_j$
for $j=1,\ldots,k$, we then obtain that
\begin{equation}\label{eq:gaussianamplitude}
 v(z)=
 \begin{cases}
 B(x)e^{-|y-a|^2/2},
 & \,\ \ \text{in}\ \ \omega\times\R^k,\\
 be^{-|y-a|^2/2},
 & \,\ \ \text{in}\ \ \R^k,
 \end{cases}
\end{equation}
where $a=(a_1,\ldots,a_k)\in\R^k$,
$B(x)>0$ in $\omega$, and $b>0$ is a constant.
Moreover, each $a_j=h_j$ is determined by $v$,
which proves the uniqueness of $a$.

If $D=\R^k$, substituting \eqref{eq:gaussianamplitude}
into \eqref{eq:problem}, we then obtain that
\[
 \log b^2=k,
 \ \ b=e^{k/2}.
\]
This proves \eqref{eq:wholegaussian}.
For $D=\omega\times\R^k$, applying
Lemma~\ref{lem:boundary}, we then deduce from
\eqref{eq:gaussianamplitude} that
\[
 B=v(\cdot,a)\in C^{2,\alpha}(\overline\omega),
 \ \ B=0
 \,\ \ \text{on}\ \ \partial\omega.
\]
Since $\omega$ is bounded and has $C^{2,\alpha}$ boundary,
we obtain that $B\in H_0^1(\omega)$.
Substituting \eqref{eq:gaussianamplitude}
into \eqref{eq:problem}, we then derive that
\begin{equation}\label{eq:transverse-amplitude-equation}
 -\Delta_xB+kB=B\log B^2
 \,\ \ \text{in}\ \ \omega,
\end{equation}
where $\Delta_x$ denotes the Laplacian with respect to $x$.
Define
\[
 U:=e^{-k/2}B
 \,\ \ \text{in}\ \ \omega.
\]
It follows from \eqref{eq:transverse-amplitude-equation}
that $U\in H_0^1(\omega)$ is a positive solution
of \eqref{eq:weak} on $\omega$.
This proves \eqref{eq:gaussianfactorization}
with the required positive solution $U$,
which completes the proof of
Lemma~\ref{lem:gaussianfactorization}.
\end{proof}

\begin{proof}[Proof of Theorem~\ref{thm:classification}]
Suppose that \eqref{eq:problem} has a positive solution
$u\in H_0^1(\Omega)$.
It follows from Proposition~\ref{prop:domaingeometry} that
either $\Omega=\R^N$ or, after an orthogonal
change of coordinates, \eqref{eq:domainclassification}
holds, where $\omega$ is a bounded convex domain
of class $C^{2,\alpha}$.
This proves the necessary condition for the existence
of a positive solution of \eqref{eq:problem}.

Conversely, suppose $\Omega=\omega\times\R^k$
with $0\le k<N$.
We deduce from Proposition~\ref{thm:bounded} that
\eqref{eq:problem} on $\omega$ has a unique positive
solution $U_\omega\in H_0^1(\omega)$.
This proves \textup{(i)} when $k=0$.
For $0<k<N$, since $U_\omega\in H_0^1(\omega)$
and $G_{k,a}\in H^1(\R^k)$, we obtain from
\eqref{eq:cylinderprofile} that
$Q_a\in H_0^1(\omega\times\R^k)$.
Substituting \eqref{eq:cylinderprofile} into
\eqref{eq:problem}, we then obtain that $Q_a$
is a positive solution of \eqref{eq:problem}
for any $a\in\R^k$.
For $\Omega=\R^N$, we calculate that the Gaussian
functions $G_{N,a}$ in \eqref{eq:wholegaussians}
are positive solutions of \eqref{eq:problem}
in $H^1(\R^N)$ for any $a\in\R^N$.
This proves the sufficient condition for the existence
of a positive solution of \eqref{eq:problem}.

We next classify all positive solutions of
\eqref{eq:problem} on unbounded domains.
For $0<k<N$, we deduce from
Proposition~\ref{thm:bounded}
and Lemma~\ref{lem:gaussianfactorization}
that any positive solution $u$ of \eqref{eq:problem}
on $\omega\times\R^k$ satisfies
\[
 u=Q_a
 \,\ \ \text{in}\ \ \omega\times\R^k
\]
for some $a\in\R^k$.
This proves \eqref{eq:cylinderprofile} for $0\le k<N$.
For $\Omega=\R^N$, we conclude from
Lemma~\ref{lem:gaussianfactorization} with $k=N$
that any positive solution $u$ of \eqref{eq:problem}
satisfies
\[
 u=G_{N,a}
 \,\ \ \text{in}\ \ \R^N
\]
for some $a\in\R^N$.
This proves \eqref{eq:wholegaussians}.
It follows from \eqref{eq:cylinderprofile}
and \eqref{eq:wholegaussians} that the positive solution
$u$ of \eqref{eq:problem} is unique up to translations
in $\mathcal L(\Omega)$.
This completes the proof of
Theorem~\ref{thm:classification}.
\end{proof}

\begin{proof}[Proof of Corollary~\ref{cor:variational}]
Fix $\rho>0$ and define
\[
 \mathcal J_D(v):=\int_D|\nabla v|^2\dd-\int_Dv^2\log v^2\dd,
 \ \ v\in\mathcal W(D).
\]
It follows from \eqref{eq:logenergy} and \eqref{eq:massconstraint} that
\begin{equation}\label{eq:mass-scaling}
 \mathcal E_\Omega(\sqrt\rho\,w)
 =\frac{\rho}{2}\bigl[\mathcal J_\Omega(w)+1-\log\rho\bigr],
 \ \ w\in\mathcal S_1(\Omega),\ \ \rho>0.
\end{equation}

Suppose first that $\mathcal E_\Omega$ admits a minimizer
$v$ on $\mathcal S_\rho(\Omega)$.
Since $\mathcal E_\Omega(|v|)=\mathcal E_\Omega(v)$,
we deduce from \eqref{eq:mass-scaling} that
$w:=|v|/\sqrt\rho$ minimizes $\mathcal J_\Omega$
on $\mathcal S_1(\Omega)$.
Define for any $\zeta\in C_c^\infty(\Omega)$, 
\[
 z_t:=w+t\zeta,\ \ t\in\R.
\]
Since $|f(s)|\le C(1+s^2)$ for $s\in\R$, we have
\begin{equation}\label{eq:entropy-variation-bound}
 \left|\frac{\partial}{\partial t}(z_t^2\log z_t^2)\right|
 =2|f(z_t)+z_t|\,|\zeta|
 \le C_\zeta(1+w^2)|\zeta|,
 \ \ |t|\le1.
\end{equation}
Noting that $w\in\mathcal W(\Omega)$ and
$(1+w^2)|\zeta|\in L^1(\Omega)$,
we then deduce from \eqref{eq:entropy-variation-bound}
that $z_t\in\mathcal W(\Omega)$ for any $|t|\le1$.
Moreover, the dominated convergence theorem yields that
\begin{equation}\label{eq:entropy-derivative}
 \left.\frac{d}{dt}\int_\Omega z_t^2\log z_t^2\dd
 \right|_{t=0}
 =2\int_\Omega(f(w)+w)\zeta\dd.
\end{equation}

 Set for sufficiently small $|t|$,
\[
 w_t:=\frac{z_t}{\norm{z_t}_{L^2(\Omega)}}.
\]
Since $w_t\in\mathcal S_1(\Omega)$, $w_0=w$ and
\[
 \mathcal J_\Omega(w_t)
 =\frac{\mathcal J_\Omega(z_t)}{\norm{z_t}_{L^2(\Omega)}^2}
 +\log\norm{z_t}_{L^2(\Omega)}^2,
\]
we obtain from \eqref{eq:entropy-derivative} that
\begin{equation}\label{eq:mass-variation}
 \begin{aligned}
  0&=\frac12\left.\frac{d}{dt}\mathcal J_\Omega(w_t)\right|_{t=0}
  =\int_\Omega\nabla w\cdot\nabla\zeta\dd
  -\int_\Omega f(w)\zeta\dd
  -\mathcal J_\Omega(w)\int_\Omega w\zeta\dd.
 \end{aligned}
\end{equation}
Define
\begin{equation}\label{eq:mass-rescaling}
 U:=e^{\mathcal J_\Omega(w)/2}w.
\end{equation}
Since $f(U)=e^{\mathcal J_\Omega(w)/2}
[f(w)+\mathcal J_\Omega(w)w]$, we deduce from \eqref{eq:mass-variation} that
$U\in H_0^1(\Omega)$ is a nontrivial nonnegative solution
of \eqref{eq:weak}.
It follows from Lemma~\ref{lem:boundary} that $U>0$ in $\Omega$.
Thus, $U$ is a positive solution of \eqref{eq:problem}.

Conversely, suppose $u$ is a positive solution of \eqref{eq:problem}.
We derive from \eqref{eq:solutionmass}, \eqref{eq:entropyintegrability}
and \eqref{eq:nehariidentity} that
\begin{equation}\label{eq:normalized-solution}
 \frac{u}{\sqrt{M_\Omega}}\in\mathcal S_1(\Omega),
 \ \ \mathcal J_\Omega\Bigl(\frac{u}{\sqrt{M_\Omega}}\Bigr)
 =\log M_\Omega.
\end{equation}
In view of \eqref{eq:mass-scaling} and \eqref{eq:normalized-solution},
it suffices to prove \eqref{eq:sharplogineq} on each of the domains
in Theorem~\ref{thm:classification}.

We first consider the case where $\Omega$ is bounded.
Since $|\Omega|<\infty$ and
$H_0^1(\Omega)\hookrightarrow L^p(\Omega)$ for $2<p<2^*$,
we conclude from \eqref{eq:energyspace} that
$\mathcal W(\Omega)=H_0^1(\Omega)$.
Using the uniqueness of positive solutions in
Proposition~\ref{thm:bounded}, we then deduce from
\cite[Lemma~3.2 and the proof of Proposition~4.4]{GalloMosconiSquassina2026}
that
\begin{equation}\label{eq:bounded-mass-comparison}
 \norm{u}_{L^2(\Omega)}^2
 \le\norm{v}_{L^2(\Omega)}^2
 \exp\Bigl(\frac{\mathcal J_\Omega(v)}{\norm{v}_{L^2(\Omega)}^2}\Bigr)
 \ \ \forall\,v\in H_0^1(\Omega)\setminus\{0\}.
\end{equation}
In view of \eqref{eq:solutionmass}, it yields from
\eqref{eq:bounded-mass-comparison} that
$\mathcal J_\Omega(v)\ge\log M_\Omega$ for any
$v\in\mathcal S_1(\Omega)$.
This proves \eqref{eq:sharplogineq} for bounded $\Omega$.

For each integer $d\ge1$, it follows from
\cite{Gross1975,Carlen1991} that
\begin{equation}\label{eq:euclideanlogineq}
 \mathcal J_{\R^d}(g)\ge d+\frac d2\log\pi
\end{equation}
for any $g\in\mathcal W(\R^d)$ satisfying
$\norm{g}_{L^2(\R^d)}=1$.
Note from \eqref{eq:wholegaussians} and \eqref{eq:solutionmass}
that $M_{\R^N}=e^N\pi^{N/2}$.
Taking $d=N$ in \eqref{eq:euclideanlogineq}, we then obtain that
\eqref{eq:sharplogineq} holds for $\Omega=\R^N$.

It remains to consider the case $\Omega=\omega\times\R^k$,
where $1\le k<N$ and $\omega$ is as in \eqref{eq:domainclassification}.
For any $v\in\mathcal S_1(\Omega)$, set
\[
 g(y):=\Bigl(\int_\omega v(x,y)^2\,dx\Bigr)^{1/2}
 \,\ \ \text{a.e. in}\ \ \R^k.
\]
Applying Fubini's theorem and the Sobolev chain rule,
we then obtain that
\begin{equation}\label{eq:slicenormgradient}
 g\in H^1(\R^k),\ \ \norm{g}_{L^2(\R^k)}=1;
 \ \ |\nabla g(y)|^2\le\int_\omega|\nabla_yv(x,y)|^2\,dx
 \,\ \ \text{a.e. in}\ \ \R^k.
\end{equation}
Since $v\in H_0^1(\Omega)$, we have
$v(\cdot,y)\in H_0^1(\omega)$ for a.e. $y\in\R^k$.
For a.e. $y\in\R^k$ satisfying $g(y)>0$,
we deduce from \eqref{eq:sharplogineq} that
\begin{equation}\label{eq:slicelogineq}
 \int_\omega v(x,y)^2\log v(x,y)^2\,dx
 \le\int_\omega|\nabla_xv(x,y)|^2\,dx
 +g(y)^2\log g(y)^2-g(y)^2\log M_\omega.
\end{equation}
If $g(y)=0$, then $v(\cdot,y)=0$ a.e. in $\omega$.
Thus, \eqref{eq:slicelogineq} holds for a.e. $y\in\R^k$.

We next prove that $g\in\mathcal W(\R^k)$.
Applying Jensen's inequality to $s\mapsto s\log s$, we then
obtain that
\begin{equation}\label{eq:slicejensen}
 g(y)^2\log g(y)^2
 \le\int_\omega v(x,y)^2\log v(x,y)^2\,dx+g(y)^2\log|\omega|
\end{equation}
for a.e. $y\in\R^k$.
It follows from \eqref{eq:slicelogineq} and \eqref{eq:slicejensen} that
for a.e. $y\in\R^k$,
\[
 \begin{aligned}
  g(y)^2|\log g(y)^2|
  &\le\int_\omega\bigl(|\nabla_xv(x,y)|^2
  +v(x,y)^2|\log v(x,y)^2|\bigr)\,dx
   +C_\omega g(y)^2, 
 \end{aligned}
\]
 where $C_\omega>0$ depends only on $\omega$.
Since $v\in\mathcal W(\Omega)$, we conclude from
\eqref{eq:slicenormgradient} that $g\in\mathcal W(\R^k)$.

Integrating \eqref{eq:slicelogineq} over $\R^k$, we then
derive from \eqref{eq:euclideanlogineq} and
\eqref{eq:slicenormgradient} that
\begin{equation}\label{eq:cylinderlogineq}
 \begin{aligned}
  \mathcal J_\Omega(v)
  &\ge\log M_\omega+\mathcal J_{\R^k}(g)
  \ge\log M_\omega+k+\frac k2\log\pi
  =\log M_\Omega,
 \end{aligned}
\end{equation}
where the last equality follows from \eqref{eq:gaussian-functions},
\eqref{eq:cylinderprofile} and \eqref{eq:solutionmass}, since
$M_\Omega=e^k\pi^{k/2}M_\omega$.
This proves \eqref{eq:sharplogineq} on $\omega\times\R^k$.
We thus conclude from \eqref{eq:sharplogineq},
\eqref{eq:mass-scaling} and \eqref{eq:normalized-solution} that
$\sqrt{\rho/M_\Omega}\,u$ minimizes $\mathcal E_\Omega$
on $\mathcal S_\rho(\Omega)$ and \eqref{eq:massminimum} holds.

Finally, let $v$ be any minimizer of $\mathcal E_\Omega$
on $\mathcal S_\rho(\Omega)$ and set $w:=|v|/\sqrt\rho$.
Since $U$ in \eqref{eq:mass-rescaling} is a positive solution
of \eqref{eq:problem}, we deduce from Theorem~\ref{thm:classification}
that for some $b\in\mathcal L(\Omega)$, 
\[
 U=u(\cdot-b)\,\ \ \text{in}\ \ \Omega. 
\]
It follows from \eqref{eq:solutionmass} and \eqref{eq:mass-rescaling}
that
\[
 |v|=\sqrt{\frac{\rho}{M_\Omega}}\,U
 \,\ \ \text{a.e. in}\ \ \Omega.
\]
Since $v/U\in H^1_{\mathrm{loc}}(\Omega)$ and
$(v/U)^2=\rho/M_\Omega$ a.e. in $\Omega$, we obtain that
\[
 \nabla(v/U)=0\,\ \ \text{a.e. in}\ \ \Omega.
\]
The connectedness of $\Omega$ therefore yields \eqref{eq:massminimizers}.
Conversely, since $\mathcal E_\Omega$ is even and invariant
under translations in $\mathcal L(\Omega)$, all functions
in \eqref{eq:massminimizers} minimize $\mathcal E_\Omega$
on $\mathcal S_\rho(\Omega)$.
For $\rho=1$, it follows from \eqref{eq:massminimum} and
\eqref{eq:mass-scaling} that equality in \eqref{eq:sharplogineq}
holds if and only if $v$ is given by \eqref{eq:massminimizers}.
This completes the proof of Corollary~\ref{cor:variational}.
\end{proof}

\section{Nondegeneracy and the linearized spectrum}\label{sec:cylinderspectrum}

The purpose of this section is to complete the proof of
Theorem~\ref{thm:globalspectrum}.
Recall from \eqref{eq:linearized} and \eqref{eq:quadraticform}
that the linearized operator $L_u$ at a positive solution
$u$ of \eqref{eq:problem} and the associated quadratic
form $q_u$ are given by
\[
 L_u=-\Delta-\log u^2-2\,\ \ \text{in}\ \ \Omega
\]
and
\[
 q_u[\phi]
 =\int_\Omega|\nabla\phi|^2\dd
 -\int_\Omega(\log u^2+2)\phi^2\dd,
 \ \ \phi\in\mathcal X_u,
\]
where
\[
 \mathcal X_u
 =\left\{\phi\in H_0^1(\Omega):\,
 \int_\Omega|\log u^2|\phi^2\dd<\infty\right\}.
\]
Here $\ind(u)$ denotes the Morse index of $u$.

To prove the nondegeneracy of the unique positive solution $U$
of \eqref{eq:problem} on a bounded convex domain $\Omega$,
we first establish the following regularity result for the
eigenfunctions of $L_U$.

\begin{lemma}\label{lem:eigenregularity}
Suppose that $N\ge1$, $0<\alpha<1$,
$\Omega\subset\R^N$ is a bounded convex domain
with boundary of class $C^{2,\alpha}$, and $U$
is the unique positive solution of \eqref{eq:problem}
on $\Omega$.
Then $\mathcal X_U=H_0^1(\Omega)$, $q_U$ is closed
and bounded below on $H_0^1(\Omega)$, and $L_U$
has compact resolvent in $L^2(\Omega)$.
Moreover, any eigenfunction $\phi$ of $L_U$ satisfies
\begin{equation}\label{eq:eigenfunction-regularity}
 \phi\in C^{2,\alpha}(\overline\Omega)\cap C^\infty(\Omega),
\end{equation}
and the estimates \eqref{eq:linearquotient}
hold for $\phi/U$.
\end{lemma}

\begin{proof}
Define
\[
 P(x):=-\log U(x)^2-2,
 \ \ x\in\Omega.
\]
It follows from \eqref{eq:distance} that
\begin{equation}\label{eq:potential}
 P(x)=-2\log d(x)+O(1)
 \ \ \text{as}\ \ d(x)\searrow0,
\end{equation}
where $d(x)=\dist(x,\partial\Omega)$ for
$x\in\overline\Omega$, as in \eqref{eq:boundarydistance}.
Since $\partial\Omega$ is of class $C^{2,\alpha}$, we have
$\log d\in L^p(\Omega)$ for any $1\le p<\infty$.
Noting that $U>0$ in $\Omega$ and $U\in C^{2,\alpha}(\overline\Omega)$,
we then deduce from \eqref{eq:potential} that there exists
$C_0>0$ such that
\[
 P\ge-C_0
 \,\ \ \text{in}\ \ \Omega;
 \ \ P\in L^p(\Omega)
 \ \ \text{for any}\ \ 1\le p<\infty.
\]

Fix $p>\max\{N/2,1\}$.
By H\"older's inequality and the Sobolev embedding
\[
 H_0^1(\Omega)\hookrightarrow L^{2p/(p-1)}(\Omega),
\]
we obtain that
\begin{equation}\label{eq:formbound}
 \int_\Omega |P|\phi^2\dd
 \le\norm{P}_{L^p(\Omega)}
 \norm{\phi}_{L^{2p/(p-1)}(\Omega)}^2
 \le C\norm{\phi}_{H^1(\Omega)}^2,
 \ \ \forall\,\phi\in H_0^1(\Omega),
\end{equation}
where $C>0$ depends on $p$, $\Omega$
and $\norm{P}_{L^p(\Omega)}$.
Since $|\log U^2|\le|P|+2$ in $\Omega$,
we deduce from \eqref{eq:formbound} that
$\mathcal X_U=H_0^1(\Omega)$.
Moreover, it follows from \eqref{eq:quadraticform} and
\eqref{eq:formbound} that for any $\phi\in H_0^1(\Omega)$,
\begin{equation}\label{eq:shifted-form-bound}
 \norm{\phi}_{H^1(\Omega)}^2
 \le q_U[\phi]+(C_0+1)\norm{\phi}_{L^2(\Omega)}^2
 \le C_1\norm{\phi}_{H^1(\Omega)}^2,
\end{equation}
where $C_1>0$ is independent of $\phi$.
Since $H_0^1(\Omega)$ is complete, we conclude from
\eqref{eq:shifted-form-bound} that $q_U$ is closed and bounded
below on $H_0^1(\Omega)$.
By the compact embedding
$H_0^1(\Omega)\hookrightarrow L^2(\Omega)$, we obtain that
$L_U$ has compact resolvent in $L^2(\Omega)$.

We next prove \eqref{eq:eigenfunction-regularity}.
Let $\phi$ be an eigenfunction of $L_U$ corresponding to
the eigenvalue $\lambda$.
It follows from \eqref{eq:linearized} that
\begin{equation}\label{eq:eigenequation}
 -\Delta\phi=(\log U^2+2+\lambda)\phi
 \,\ \ \text{weakly in}\ \ \Omega,
 \ \ \phi\in H_0^1(\Omega).
\end{equation}
Applying Kato's inequality, we then derive from
\eqref{eq:eigenequation} that
\begin{equation}\label{eq:eigen-kato}
 -\Delta|\phi|
 \le(\lambda-P)|\phi|
 \le C_\lambda|\phi|
 \,\ \ \text{weakly in}\ \ \Omega,
\end{equation}
where $C_\lambda:=\max\{C_0+\lambda,0\}$.
Since $|\phi|\in H_0^1(\Omega)$, applying the global $L^\infty$
estimate in \cite[Chapter~8]{GilbargTrudinger2001}, we deduce
from \eqref{eq:eigen-kato} that $\phi\in L^\infty(\Omega)$.
Thus
\[
 (\log U^2+2+\lambda)\phi\in L^p(\Omega)
 \ \ \text{for any}\ \ 1<p<\infty,
\]
since $\log U\in L^p(\Omega)$.
Applying the global Dirichlet $W^{2,p}$ estimates in
\cite[Chapter~9]{GilbargTrudinger2001}, we then obtain from
\eqref{eq:eigenequation} that
\[
 \phi\in W^{2,p}(\Omega)
 \ \ \text{for any}\ \ 1<p<\infty.
\]
Fix $p>N/(1-\alpha)$. Since
$W^{2,p}(\Omega)\hookrightarrow C^{1,\alpha}(\overline\Omega)$
and $\phi=0$ on $\partial\Omega$ in the sense of traces,
we obtain that
\[
 \phi\in C^{1,\alpha}(\overline\Omega),
 \ \ |\phi|\le Cd\,\ \ \text{in}\ \ \Omega.
\]
It follows from \eqref{eq:distance} that
$\phi/U\in L^\infty(\Omega)$.
Noting that $\log U\in L^p(\Omega)$ and
$U\in C^{2,\alpha}(\overline\Omega)$, we then obtain that
\begin{equation}\label{eq:eigenholder}
 \nabla(\phi\log U)=(\log U)\nabla\phi+\frac{\phi}{U}\nabla U
 \in L^p(\Omega;\R^N).
\end{equation}
Since $\phi\log U\in L^p(\Omega)$ and
$W^{1,p}(\Omega)\hookrightarrow C^{0,\alpha}(\overline\Omega)$,
we deduce from \eqref{eq:eigenholder} that
\[
 \phi\log U\in C^{0,\alpha}(\overline\Omega).
\]
Applying the global Dirichlet Schauder estimate
in \cite[Chapter~6]{GilbargTrudinger2001},
we then derive from \eqref{eq:eigenequation} that
\[
 \phi\in C^{2,\alpha}(\overline\Omega).
\]
Since $\log U^2+2+\lambda\in C^\infty(\Omega)$,
applying \cite[Theorem~6.17]{GilbargTrudinger2001} repeatedly
to \eqref{eq:eigenequation}, we obtain that
$\phi\in C^\infty(\Omega)$.
This proves \eqref{eq:eigenfunction-regularity}.
Since $\phi=0$ on $\partial\Omega$, we finally conclude from
Lemma~\ref{lem:quotients} that \eqref{eq:linearquotient}
holds for $\phi/U$, which completes the proof of
Lemma~\ref{lem:eigenregularity}.
\end{proof}

To prove that $-2$ is the only nonpositive eigenvalue
of $L_U$, we next establish an integral identity
similar to \eqref{eq:nonlinearidentity}.
Let $W=-\log U$ as in \eqref{eq:boundedcurvature}
and define for any eigenfunction $\phi$ of $L_U$
corresponding to an eigenvalue $\lambda$,
\begin{equation}\label{eq:spectral-quotient}
 \psi:=\frac{\phi}{U}\,\ \ \text{in}\ \ \Omega,
 \ \ \mu:=\lambda+2.
\end{equation}

\begin{lemma}\label{lem:spectralidentities}
Suppose that $\Omega$ and $U$ are as in
Lemma~\ref{lem:eigenregularity} and $\phi$ is an
eigenfunction of $L_U$ with eigenvalue $\lambda$.
Then $\psi$ and $\mu$ as in
\eqref{eq:spectral-quotient} satisfy
\begin{equation}\label{eq:spectralidentity}
 \int_\Omega U^2\left\{
 |D^2\psi|^2+
 (2D^2W-\mu I)(\nabla\psi,\nabla\psi)
 \right\}\dd=0.
\end{equation}
\end{lemma}

\begin{proof}
Since $\phi=U\psi$ in $\Omega$, we derive from
\eqref{eq:problem}, \eqref{eq:linearized} and
\eqref{eq:weightedoperator} that
\[
 L_U\phi=U(-A_U\psi-2\psi)
 \,\ \ \text{in}\ \ \Omega.
\]
It follows from \eqref{eq:eigenequation}
and \eqref{eq:spectral-quotient} that
\begin{equation}\label{eq:psiequation}
 -A_U\psi=\mu\psi\,\ \ \text{in}\ \ \Omega.
\end{equation}
Applying \eqref{eq:bochner} to $\psi$,
we then derive from \eqref{eq:psiequation} that
\begin{equation}\label{eq:spectralpointwise}
 \frac12 A_U|\nabla\psi|^2
 =|D^2\psi|^2+(2D^2W-\mu I)(\nabla\psi,\nabla\psi)
 \,\ \ \text{in}\ \ \Omega.
\end{equation}
For any $0<\varepsilon<\varepsilon_0$,
multiplying \eqref{eq:spectralpointwise} by $U^2$
and integrating by parts over $\Omega_\varepsilon$,
we then derive from \eqref{eq:weightedoperator} that
\begin{equation}\label{eq:spectralflux}
 \begin{aligned}
  &\int_{\Omega_\varepsilon}U^2
  \left[|D^2\psi|^2+2D^2W(\nabla\psi,\nabla\psi)\right]\dd\\
  &\ =\mu\int_{\Omega_\varepsilon}U^2|\nabla\psi|^2\dd
  +\frac12\int_{\partial\Omega_\varepsilon}
  U^2\partial_{\nu_\varepsilon}|\nabla\psi|^2\ds,
 \end{aligned}
\end{equation}
where $\Omega_\varepsilon$ and $\varepsilon_0>0$ are as in
\eqref{eq:interior-domain} and \eqref{eq:interior-boundary-area},
respectively, and $\nu_\varepsilon$ denotes the exterior unit
normal to $\partial\Omega_\varepsilon$.

As in the proof of \eqref{eq:nonlinearfluxlimit},
we derive from \eqref{eq:distance}, \eqref{eq:linearquotient}
and \eqref{eq:interior-boundary-area} that
\begin{equation}\label{eq:spectralfluxlimit}
 \left|\int_{\partial\Omega_\varepsilon}
 U^2\partial_{\nu_\varepsilon}|\nabla\psi|^2\ds\right|
 \le C\varepsilon|\partial\Omega_\varepsilon|\to0
 \ \ \text{as}\ \ \varepsilon\searrow0,
\end{equation}
where $C>0$ is independent of $\varepsilon$.
Moreover, since
$U\in L^2(\Omega)$ and $|\nabla\psi|\le C$ in $\Omega$,
$U^2|\nabla\psi|^2\in L^1(\Omega)$. 
Note from \eqref{eq:boundedcurvature} that
\[
 |D^2\psi|^2+2D^2W(\nabla\psi,\nabla\psi)\ge0
 \,\ \ \text{in}\ \ \Omega.
\]
Letting $\varepsilon\searrow0$ in \eqref{eq:spectralflux}
and applying the monotone convergence theorem, we then deduce
from \eqref{eq:spectralfluxlimit} that \eqref{eq:spectralidentity}
holds, which completes the proof of Lemma~\ref{lem:spectralidentities}.
\end{proof}

We now apply Lemma~\ref{lem:spectralidentities} to prove
the nondegeneracy of $U$ in $H_0^1(\Omega)$.

\begin{proposition}\label{prop:boundedspectrum}
Suppose $\Omega$ and $U$ are as in Lemma~\ref{lem:eigenregularity}.
Then $L_U$ has compact resolvent in $L^2(\Omega)$ and its only
nonpositive eigenvalue is the simple eigenvalue $-2$.
Moreover, $U$ is nondegenerate in $H_0^1(\Omega)$ and
$\ind(U)=1$.
\end{proposition}

\begin{proof}
It follows from Lemma~\ref{lem:eigenregularity} that
$L_U$ has compact resolvent in $L^2(\Omega)$.
Denote by $\lambda_1(L_U)\le\lambda_2(L_U)\le\cdots$
the eigenvalues of $L_U$ counted with multiplicity.
We first prove that
\begin{equation}\label{eq:boundedspectrum}
 \lambda_1(L_U)=-2<0<\lambda_2(L_U).
\end{equation}
Suppose $w\in H_0^1(\Omega)$ satisfies $L_Uw=\lambda w$
in the sense of distributions for some $\lambda\in\R$.
By the density of $C_c^\infty(\Omega)$ in $H_0^1(\Omega)$
and the Cauchy--Schwarz inequality, we deduce from
\eqref{eq:formbound} that
\begin{equation}\label{eq:bounded-weak-eigenvalue}
 \int_\Omega\nabla w\cdot\nabla\zeta\dd
 -\int_\Omega(\log U^2+2)w\zeta\dd
 =\lambda\int_\Omega w\zeta\dd
 \ \ \forall\,\zeta\in H_0^1(\Omega).
\end{equation}
Since $\mathcal X_U=H_0^1(\Omega)$ and $L_U$ is associated
with $q_U$, we conclude that
\[
 w\in\operatorname{Dom}(L_U),
 \ \ L_Uw=\lambda w\,\ \ \text{in}\ \ L^2(\Omega).
\]
In particular, it follows from \eqref{eq:problem} and
\eqref{eq:linearized} that $U$ is an eigenfunction of $L_U$
corresponding to $-2$.
Let $\phi$ be an eigenfunction of $L_U$ corresponding to
an eigenvalue $\lambda\le0$. Let $\psi$ and $\mu$ be as in
\eqref{eq:spectral-quotient}. Since $\mu=\lambda+2\le2$,
we deduce from \eqref{eq:boundedcurvature} that
\[
 2D^2W-\mu I>0\,\ \ \text{in}\ \ \Omega.
\]
Since $U>0$ in $\Omega$, we conclude from \eqref{eq:spectralidentity}
that $\nabla\psi=0$ in $\Omega$.
Thus, $\psi=c$ in $\Omega$ for some $c\ne0$, since $\Omega$
is connected and $\phi\not\equiv0$ in $\Omega$.
It then follows from \eqref{eq:spectral-quotient} and
\eqref{eq:psiequation} that
\[
 \mu=0,\ \ \lambda=-2,\ \ \phi=cU\,\ \ \text{in}\ \ \Omega.
\]
Consequently, $-2$ is the only nonpositive eigenvalue of $L_U$
and $\ker(L_U+2)=\operatorname{span}\{U\}$.
This proves \eqref{eq:boundedspectrum} and hence $\ind(U)=1$.

Finally, if $\phi\in H_0^1(\Omega)$ satisfies $L_U\phi=0$
in the sense of distributions, we deduce from
\eqref{eq:bounded-weak-eigenvalue} with $\lambda=0$
that $\phi\in\ker L_U$.
It implies from \eqref{eq:boundedspectrum} that $\phi=0$.
This proves the nondegeneracy of $U$ in $H_0^1(\Omega)$,
which completes the proof of Proposition~\ref{prop:boundedspectrum}.
\end{proof}

We next determine the spectrum of $L_u$ when $\Omega$ is
unbounded. It follows from Theorem~\ref{thm:classification}
that it suffices to consider $L_{Q_a}$ on $\omega\times\R^k$
and $L_{G_{N,a}}$ on $\R^N$, where $Q_a$ and $G_{N,a}$ are
given by \eqref{eq:cylinderprofile} and \eqref{eq:wholegaussians},
respectively. Denote by $\sigma(L_u)$ the spectrum of $L_u$
in $L^2(\Omega)$.
Set $\N_0:=\{0,1,2,\ldots\}$ and define the normalized
Hermite functions by
\[
 h_n(t):=(2^n n!\sqrt\pi)^{-1/2}H_n(t)e^{-t^2/2},
 \ \ t\in\R,\ \ n\in\N_0,
\]
where $H_n$ is the Hermite polynomial of degree $n$ with
leading coefficient $2^n$. Define for each integer $d\ge1$,
\begin{equation}\label{eq:hermite-functions}
 h_\nu(y):=\prod_{\ell=1}^d h_{\nu_\ell}(y_\ell),
 \ \ |\nu|:=\sum_{\ell=1}^d\nu_\ell,
 \ \ y\in\R^d,\ \ \nu\in\N_0^d.
\end{equation}
It follows from \cite[Section~1.1]{Thangavelu1993} that
$\{h_\nu:\,\nu\in\N_0^d\}$ is an orthonormal basis of
$L^2(\R^d)$ and
\begin{equation}\label{eq:hermite-equation}
 (-\Delta_y+|y|^2-d)h_\nu=2|\nu|h_\nu
 \,\ \ \text{in}\ \ \R^d,\ \ \nu\in\N_0^d.
\end{equation}

Let $\omega\subset\R^m$ be a bounded convex domain of
class $C^{2,\alpha}$, where $m\ge1$ and $0<\alpha<1$.
Let $U_\omega$ be the unique positive solution of
\eqref{eq:problem} on $\omega$ given by
Proposition~\ref{thm:bounded}.
Denote by $\lambda_1^\omega\le\lambda_2^\omega\le\cdots$
the eigenvalues of $L_{U_\omega}$ counted with multiplicity
and by $\{\varphi_j\}_{j\ge1}$ a corresponding orthonormal
basis of $L^2(\omega)$.

\begin{lemma}\label{lem:productspectrum}
Suppose that $N\ge1$, $0<\alpha<1$, $\Omega\subset\R^N$
is an unbounded convex domain with locally $C^{2,\alpha}$
boundary, and $u$ is a positive solution of
\eqref{eq:problem} on $\Omega$.
Then
\begin{equation}\label{eq:unbounded-form-domain}
 \mathcal X_u
 =\{\phi\in H_0^1(\Omega):\,|z|\phi\in L^2(\Omega)\}.
\end{equation}
Moreover, $q_u$ is closed and bounded below on
$\mathcal X_u$ and $L_u$ has compact resolvent in
$L^2(\Omega)$.
If $\phi\in H_0^1(\Omega)$ satisfies
$L_u\phi=\lambda\phi$ in the sense of distributions
for some $\lambda\in\R$, then
\begin{equation}\label{eq:distributional-domain}
 \phi\in\operatorname{Dom}(L_u),
 \ \ L_u\phi=\lambda\phi\,\ \ \text{in}\ \ L^2(\Omega).
\end{equation}
Furthermore, the following conclusions hold.

\noindent\textup{(i)} If $\Omega=\omega\times\R^k$
and $u=Q_a$ as in \eqref{eq:cylinderprofile},
where $N=m+k$, $k\ge1$ and $a\in\R^k$,
then $\{\varphi_j(x)h_\nu(y-a)\}_{j\ge1,\,\nu\in\N_0^k}$
is an orthonormal eigenbasis of $L_{Q_a}$ in $L^2(\Omega)$
and
\begin{align}
 \sigma(L_{Q_a})
 &=\{\lambda_j^\omega+2n:\,j\ge1,\ \ n\in\N_0\},
 \label{eq:productspectrum}\\
 \dim\ker(L_{Q_a}-\Lambda)
 &=\sum_{\substack{j\ge1,\ n\ge0\\
 \lambda_j^\omega+2n=\Lambda}}
 \binom{n+k-1}{k-1},
 \ \ \Lambda\in\sigma(L_{Q_a}).
 \label{eq:productmultiplicity}
\end{align}

\noindent\textup{(ii)} If $\Omega=\R^N$ and $u=G_{N,a}$
as in \eqref{eq:wholegaussians}, where $a\in\R^N$,
then $\{h_\nu(z-a)\}_{\nu\in\N_0^N}$
is an orthonormal eigenbasis of $L_{G_{N,a}}$ in $L^2(\R^N)$
and
\begin{equation}\label{eq:wholespectrum}
 \begin{aligned}
  \sigma(L_{G_{N,a}})&=\{2n-2:\,n\in\N_0\},\\
  \dim\ker(L_{G_{N,a}}-(2n-2))
  &=\binom{n+N-1}{N-1},\ \ n\in\N_0.
 \end{aligned}
\end{equation}
\end{lemma}

\begin{proof}
We first prove \eqref{eq:unbounded-form-domain}.
Let $\phi\in H_0^1(\Omega)$.
If $\Omega=\omega\times\R^k$, then
$\phi(\cdot,y)\in H_0^1(\omega)$ for a.e. $y\in\R^k$.
Applying \eqref{eq:formbound} to $\phi(\cdot,y)$
and integrating with respect to $y$ over $\R^k$,
we then obtain that
\begin{equation}\label{eq:cylinderformbound}
 \int_\Omega|\log U_\omega^2|\phi^2\,dx\,dy
 \le C\int_\Omega\bigl(|\nabla_x\phi|^2+\phi^2\bigr)\,dx\,dy,
\end{equation}
where $C>0$ is independent of $\phi$.
Note from \eqref{eq:gaussian-functions} and
\eqref{eq:cylinderprofile} that
\begin{equation}\label{eq:product-potential}
 \log Q_a(x,y)^2=\log U_\omega(x)^2+k-|y-a|^2
 \,\ \ \text{in}\ \ \Omega.
\end{equation}
Since $U_\omega\in L^\infty(\omega)$, we deduce from
\eqref{eq:product-potential} that
\[
 |y-a|^2\le|\log Q_a^2|+C,
 \ \ |\log Q_a^2|\le|\log U_\omega^2|+k+|y-a|^2
 \,\ \ \text{in}\ \ \Omega.
\]
It then follows from \eqref{eq:cylinderformbound} that
\[
 \int_\Omega|\log Q_a^2|\phi^2\,dx\,dy<\infty
 \ \ \Longleftrightarrow\ \ |y-a|\phi\in L^2(\Omega)
 \ \ \Longleftrightarrow\ \ |z|\phi\in L^2(\Omega),
\]
where the last equivalence holds since $\phi\in L^2(\Omega)$
and $\omega$ is bounded.

For $\Omega=\R^N$, it follows from \eqref{eq:wholegaussians} that
\begin{equation}\label{eq:gaussian-potential}
 \log G_{N,a}(z)^2=N-|z-a|^2
 \,\ \ \text{in}\ \ \R^N.
\end{equation}
Since $\phi\in L^2(\R^N)$, we deduce from
\eqref{eq:gaussian-potential} that
\[
 \int_{\R^N}|\log G_{N,a}^2|\phi^2\,dz<\infty
 \ \ \Longleftrightarrow\ \ |z-a|\phi\in L^2(\R^N)
 \ \ \Longleftrightarrow\ \ |z|\phi\in L^2(\R^N).
\]
This proves \eqref{eq:unbounded-form-domain} in both cases.

We now prove that $q_u$ is closed and bounded below on $\mathcal X_u$.
Define
\begin{equation}\label{eq:cylindernorm}
 \norm{\phi}_{\mathcal X_u}^2
 :=\int_\Omega\bigl[|\nabla\phi|^2+(1+|z|^2)\phi^2\bigr]\,dz,
 \ \ \phi\in\mathcal X_u.
\end{equation}
Noting that $\log U_\omega^2$ is bounded above in $\omega$, 
we then obtain from \eqref{eq:product-potential} and
\eqref{eq:gaussian-potential} that
\[
 -\log u^2-2\ge\frac{|z|^2}{2}-C
 \,\ \ \text{in}\ \ \Omega.
\]
We thus derive from \eqref{eq:quadraticform} and
\eqref{eq:cylinderformbound}--\eqref{eq:cylindernorm}
that there exist $C_0,c,C>0$ such that
\begin{equation}\label{eq:unbounded-form-bound}
 c\norm{\phi}_{\mathcal X_u}^2
 \le q_u[\phi]+C_0\norm{\phi}_{L^2(\Omega)}^2
 \le C\norm{\phi}_{\mathcal X_u}^2
 \ \ \forall\,\phi\in\mathcal X_u.
\end{equation}
Since $\mathcal X_u$ is complete under the norm in
\eqref{eq:cylindernorm}, we conclude from
\eqref{eq:unbounded-form-bound} that $q_u$ is closed
and bounded below on $\mathcal X_u$.

Let $\chi_R(z)$ be given by \eqref{eq:cutoff-family} for $n=N$.
For any $\phi\in\mathcal X_u$, it follows from
\eqref{eq:cylindernorm} that
\begin{equation}\label{eq:cutoff-form-convergence}
 \chi_R\phi\to\phi\,\ \ \text{in}\ \ \mathcal X_u
 \ \ \text{as}\ \ R\to\infty.
\end{equation}
Moreover, since $\operatorname{supp}\chi_R\subset\overline{B_{2R}}$,
we have
\begin{equation}\label{eq:cutoff-form-bound}
 \norm{\chi_R\phi}_{\mathcal X_u}\le C_R\norm{\phi}_{H^1(\Omega)}
 \ \ \forall\,\phi\in H_0^1(\Omega),
\end{equation}
where $C_R>0$ is independent of $\phi$.
By the density of $C_c^\infty(\Omega)$ in $H_0^1(\Omega)$,
we then deduce from \eqref{eq:cutoff-form-convergence}
and \eqref{eq:cutoff-form-bound} that
$C_c^\infty(\Omega)$ is dense in $\mathcal X_u$.

To prove \eqref{eq:distributional-domain}, suppose
$\phi\in H_0^1(\Omega)$ satisfies $L_u\phi=\lambda\phi$
in the sense of distributions for some $\lambda\in\R$.
Choose $\phi_i\in C_c^\infty(\Omega)$ such that
\[
 \phi_i\to\phi\,\ \ \text{in}\ \ H_0^1(\Omega)
 \ \ \text{as}\ \ i\to\infty.
\]
For any fixed $R\ge1$, we obtain from \eqref{eq:cutoff-form-bound}
that
\[
 \chi_R\phi_i\to\chi_R\phi\,\ \ \text{in}\ \ \mathcal X_u
 \ \ \text{as}\ \ i\to\infty.
\]
Taking $\chi_R^2\phi_i$ as a test function in $L_u\phi=\lambda\phi$
and letting $i\to\infty$,
we then derive from \eqref{eq:quadraticform} and
\eqref{eq:unbounded-form-bound} that
\begin{equation}\label{eq:distributionalmoment}
 \begin{aligned}
 c\norm{\chi_R\phi}_{\mathcal X_u}^2
 &\le q_u[\chi_R\phi]+C_0\norm{\chi_R\phi}_{L^2(\Omega)}^2\\
 &=(\lambda+C_0)\norm{\chi_R\phi}_{L^2(\Omega)}^2
 +\int_\Omega|\nabla\chi_R|^2\phi^2\,dz
 \le C_\lambda\norm{\phi}_{L^2(\Omega)}^2,
 \end{aligned}
\end{equation}
where $C_\lambda>0$ is independent of $R\ge1$
since $0\le\chi_R\le1$ and $|\nabla\chi_R|\le C/R$.
Applying Fatou's lemma to $|z|^2\chi_R^2\phi^2$ as $R\to\infty$,
we then deduce from \eqref{eq:cylindernorm} and
\eqref{eq:distributionalmoment} that $|z|\phi\in L^2(\Omega)$.
Thus, $\phi\in\mathcal X_u$.
Since $C_c^\infty(\Omega)$ is dense in $\mathcal X_u$,
the equation $L_u\phi=\lambda\phi$ holds weakly for any
test function in $\mathcal X_u$, which proves
\eqref{eq:distributional-domain}.

We next prove \eqref{eq:productspectrum} and
\eqref{eq:productmultiplicity} for $\Omega=\omega\times\R^k$.
It follows from \eqref{eq:linearized} and \eqref{eq:product-potential}
that
\begin{equation}\label{eq:operatorsplitting}
 L_{Q_a}=L_{U_\omega}-\Delta_y+|y-a|^2-k
 \,\ \ \text{in}\ \ \omega\times\R^k.
\end{equation}
For any $j\ge1$ and $\nu\in\N_0^k$, we have
$\varphi_j(x)h_\nu(y-a)\in H_0^1(\Omega)$.
Since $L_{U_\omega}\varphi_j=\lambda_j^\omega\varphi_j$ in
$\omega$, we derive from \eqref{eq:hermite-equation} and
\eqref{eq:operatorsplitting} that
\begin{equation}\label{eq:product-eigenfunctions}
 L_{Q_a}\bigl(\varphi_j(x)h_\nu(y-a)\bigr)
 =(\lambda_j^\omega+2|\nu|)\varphi_j(x)h_\nu(y-a)
 \,\ \ \text{in}\ \ \Omega.
\end{equation}
We therefore deduce from \eqref{eq:distributional-domain} that
$\varphi_j(x)h_\nu(y-a)\in\operatorname{Dom}(L_{Q_a})$.
Applying Fubini's theorem, we then obtain that
the functions in \eqref{eq:product-eigenfunctions}
form an orthonormal basis of $L^2(\Omega)$.

It follows from Proposition~\ref{prop:boundedspectrum} that
\[
 \lambda_1^\omega=-2,\ \ \lambda_j^\omega\to+\infty
 \ \ \text{as}\ \ j\to\infty.
\]
Thus for any fixed $M\in\R$, there are only
finitely many pairs $(j,\nu)$ satisfying
\[
 \lambda_j^\omega+2|\nu|\le M.
\]
Since $(L_{Q_a}+3)^{-1}$ is diagonal in the orthonormal
basis given in \eqref{eq:product-eigenfunctions} and
\[
 (\lambda_j^\omega+2|\nu|+3)^{-1}\to0
 \ \ \text{as}\ \ j+|\nu|\to\infty,
\]
we conclude that $L_{Q_a}$ has compact resolvent in $L^2(\Omega)$
and \eqref{eq:productspectrum} holds.
Moreover, for each integer $n\ge0$, there are
$\binom{n+k-1}{k-1}$ indices $\nu\in\N_0^k$ satisfying $|\nu|=n$.
Summing over all pairs $(j,n)$ satisfying
$\lambda_j^\omega+2n=\Lambda$, we then obtain that
\eqref{eq:productmultiplicity} holds.

Finally, for $\Omega=\R^N$, we derive from
\eqref{eq:linearized} and \eqref{eq:gaussian-potential} that
\[
 L_{G_{N,a}}=-\Delta+|z-a|^2-N-2
 \,\ \ \text{in}\ \ \R^N.
\]
Applying \eqref{eq:hermite-equation} for $d=N$,
we then obtain that $\{h_\nu(\cdot-a)\}_{\nu\in\N_0^N}$
is an orthonormal basis of $L^2(\R^N)$ and that
\begin{equation}\label{eq:whole-eigenfunctions}
 L_{G_{N,a}}h_\nu(\cdot-a)
 =(2|\nu|-2)h_\nu(\cdot-a)
 \,\ \ \text{in}\ \ \R^N,\ \ \nu\in\N_0^N.
\end{equation}
It follows from \eqref{eq:distributional-domain} that
$h_\nu(\cdot-a)\in\operatorname{Dom}(L_{G_{N,a}})$
since $h_\nu(\cdot-a)\in H^1(\R^N)$.
Since $(2|\nu|+1)^{-1}\to0$ as $|\nu|\to\infty$,
we conclude that $(L_{G_{N,a}}+3)^{-1}$ is compact in $L^2(\R^N)$.
Counting the indices $\nu\in\N_0^N$ satisfying $|\nu|=n$,
we then deduce from \eqref{eq:whole-eigenfunctions} that
\eqref{eq:wholespectrum} holds, which completes the proof of
Lemma~\ref{lem:productspectrum}.
\end{proof}

\begin{proof}[Proof of Theorem~\ref{thm:globalspectrum}]
We first consider the case where $\Omega$ is bounded.
It follows from Proposition~\ref{prop:boundedspectrum} that
$L_u$ has compact resolvent in $L^2(\Omega)$, its only
nonpositive eigenvalue is the simple eigenvalue $-2$ and
$u$ is nondegenerate in $H_0^1(\Omega)$.
Since $\mathcal L(\Omega)=\{0\}$, we conclude from
\eqref{eq:boundedcurvature} and \eqref{eq:boundedspectrum}
that \eqref{eq:globalnullspace} and \eqref{eq:globalcurvature}
hold when $\Omega$ is bounded.

Suppose now that $\Omega$ is unbounded and $\Omega\ne\R^N$.
It yields from Theorem~\ref{thm:classification} that after
an orthogonal change of coordinates,
\[
 \Omega=\omega\times\R^k,\ \ 1\le k<N,
 \ \ u=Q_a\,\ \ \text{in}\ \ \Omega
\]
for some $a\in\R^k$, where $\omega\subset\R^{N-k}$ and $Q_a$
are given in \eqref{eq:domainclassification} and
\eqref{eq:cylinderprofile}, respectively.
We deduce from Lemma~\ref{lem:productspectrum} that
$L_{Q_a}$ has compact resolvent in $L^2(\Omega)$.
Since $L_{U_\omega}U_\omega=-2U_\omega$ in $\omega$,
we obtain from \eqref{eq:boundedspectrum} that
\[
 \lambda_1^\omega=-2<0<\lambda_2^\omega,
 \ \ \varphi_1=cU_\omega\,\ \ \text{in}\ \ \omega
\]
for some $c\ne0$.
It then follows from \eqref{eq:productspectrum} and
\eqref{eq:productmultiplicity} that $-2$ is simple and is the
only negative eigenvalue of $L_{Q_a}$. Thus, $\ind(Q_a)=1$. Moreover,
\[
 \lambda_j^\omega+2|\nu|=0
 \ \ \Longleftrightarrow\ \ j=1\ \ \text{and}\ \ |\nu|=1.
\]
Differentiating \eqref{eq:cylinderprofile} in $y_\ell$, we then
obtain that
\[
 \partial_{y_\ell}Q_a=-(y_\ell-a_\ell)Q_a
 \,\ \ \text{in}\ \ \Omega,\ \ \ell=1,\ldots,k.
\]
Since $h_1(t)=\sqrt2\,t h_0(t)$ for $t\in\R$, we derive from
\eqref{eq:hermite-functions} and \eqref{eq:product-eigenfunctions}
that
\[
 \ker L_{Q_a}
 =\operatorname{span}\{\partial_{y_1}Q_a,\ldots,\partial_{y_k}Q_a\},
 \ \ \dim\ker L_{Q_a}=k.
\]
It follows from \eqref{eq:domainproduct} that
\eqref{eq:globalnullspace} holds on $\omega\times\R^k$.

Differentiating \eqref{eq:cylinderprofile} twice, we then
obtain that
\begin{equation}\label{eq:producthessian}
 D^2(-\log Q_a)(x,y)
 =\begin{pmatrix}
 D_x^2(-\log U_\omega)(x)&0\\
 0&I_k
 \end{pmatrix}
 \,\ \ \text{in}\ \ \omega\times\R^k.
\end{equation}
It follows from \eqref{eq:boundedcurvature} and
\eqref{eq:producthessian} that
\[
 D^2(-\log Q_a)\ge I_N\,\ \ \text{in}\ \ \Omega;
 \ \ \ker\bigl(D^2(-\log Q_a)(x,y)-I_N\bigr)=\{0\}\times\R^k
 \ \ \forall\,(x,y)\in\Omega,
\]
which proves \eqref{eq:globalcurvature}.

Finally, consider the case $\Omega=\R^N$.
We deduce from Theorem~\ref{thm:classification} that
$u=G_{N,a}$ in $\R^N$ for some $a\in\R^N$.
It follows from Lemma~\ref{lem:productspectrum} that $L_{G_{N,a}}$
has compact resolvent in $L^2(\R^N)$ and its only negative
eigenvalue is the simple eigenvalue $-2$.
Since
\[
 \partial_{z_\ell}G_{N,a}=-(z_\ell-a_\ell)G_{N,a}
 \,\ \ \text{in}\ \ \R^N,\ \ \ell=1,\ldots,N,
\]
we derive from
\eqref{eq:hermite-functions}, \eqref{eq:wholespectrum} and
\eqref{eq:whole-eigenfunctions} that
\[
 \begin{gathered}
  \ker L_{G_{N,a}}
  =\operatorname{span}\{\partial_{z_1}G_{N,a},\ldots,
  \partial_{z_N}G_{N,a}\},\ \
  \dim\ker L_{G_{N,a}}=N,\ \ \ind(G_{N,a})=1.
 \end{gathered}
\]
Moreover, it follows from \eqref{eq:wholegaussians} that
$D^2(-\log G_{N,a})=I_N$ in $\R^N$.
Thus \eqref{eq:globalnullspace} and \eqref{eq:globalcurvature}
hold for $\Omega=\R^N$, since $\mathcal L(\R^N)=\R^N$.
Taking $\lambda=0$ in \eqref{eq:distributional-domain},
we then conclude that any $\phi\in H_0^1(\Omega)$ satisfying
$L_u\phi=0$ in the sense of distributions belongs to $\ker L_u$
in both unbounded cases, which completes the proof of
Theorem~\ref{thm:globalspectrum}.
\end{proof}

Denote by $\gamma(\Omega)$ the smallest positive eigenvalue
of $L_u$ at a positive solution $u$ of \eqref{eq:problem}.
When $\Omega=\omega\times\R^k$ and $1\le k<N$, we have
\[
 \lambda_1^\omega+2n=2n-2,\ \ n\in\N_0,
 \ \ \lambda_j^\omega+2n\ge\lambda_2^\omega>0,
 \ \ j\ge2,\ \ n\in\N_0.
\]
We thus deduce from \eqref{eq:boundedspectrum},
\eqref{eq:productspectrum} and \eqref{eq:wholespectrum} that
\begin{equation}\label{eq:positivegap}
 \gamma(\Omega)=
 \begin{cases}
 \lambda_2^\omega,&\Omega=\omega\ \text{is bounded},\\
 \min\{\lambda_2^\omega,2\},&\Omega=\omega\times\R^k,\ \ 1\le k<N,\\
 2,&\Omega=\R^N,
 \end{cases}
\end{equation}
where $\lambda_2^\omega$ denotes the second eigenvalue of
$L_{U_\omega}$ in $L^2(\omega)$. In particular, $\gamma(\Omega)$
is independent of the translation parameter $a$.

\section*{Statements and Declarations}

\paragraph{Data Availability.}
Data sharing is not applicable to this article, as no datasets were generated or analyzed
during the current study.

\paragraph{Competing Interests.}
On behalf of all authors, the corresponding author declares that the authors have
no competing interests, including financial or proprietary interests in any material
discussed in this article.

\paragraph{Declaration of AI-assisted tools.} 
During the preparation of
this work, the authors used ChatGPT-6.3 Astra and Codex to assist with calculations, the review of mathematical arguments
and calculations, and language editing, including grammar and spelling corrections. After using these tools, the
authors reviewed and edited the content as needed and take full responsibility for the content of the published
article.


\begin{thebibliography}{29}

\bibitem{AnFang2025}
X.~M. An and Y.~N. Fang, \emph{Existence and uniqueness of positive ground state solutions of general logarithmic {Schr{\"o}dinger} equations}, J. Differential Equations \textbf{422} (2025), 57--77.

\bibitem{BakryEmery1985}
D.~Bakry and M.~{\'E}mery.
\newblock \emph{Diffusions hypercontractives}.
\newblock In J.~Az{\'e}ma and M.~Yor, editors, \emph{S{\'e}minaire de Probabilit{\'e}s XIX 1983/84}, volume 1123 of \emph{Lecture Notes in Mathematics}, pages 177--206. Springer-Verlag, Berlin, 1985.

\bibitem{BartolucciCosentinoDuttaThizy2026}
D.~Bartolucci, P.~Cosentino, R.~Dutta, and P.-D. Thizy.
\newblock \emph{Uniqueness of positive solutions of the planar {Lane--Emden} equation on bounded convex domains}.
\newblock Preprint, arXiv:2612.01713, 2026.

\bibitem{BerestyckiCaffarelliNirenberg1997}
H.~Berestycki, L.~Caffarelli, and L.~Nirenberg, \emph{Further qualitative properties for elliptic equations in unbounded domains}, Ann. Scuola Norm. Sup. Pisa Cl. Sci. (4) \textbf{25}~(\mbox{1--2}) (1997), 69--94.

\bibitem{BialynickiBirulaMycielski1975}
I.~Bia{\l}ynicki-Birula and J.~Mycielski, \emph{Wave equations with logarithmic nonlinearities}, Bull. Acad. Polon. Sci. S{\'e}r. Sci. Math. Astronom. Phys. \textbf{23}~(\mbox{4}) (1975), 461--466.

\bibitem{BialynickiBirulaMycielski1976}
I.~Bia{\l}ynicki-Birula and J.~Mycielski, \emph{Nonlinear wave mechanics}, Ann. Physics \textbf{100}~(\mbox{1--2}) (1976), 62--93.

\bibitem{BrascampLieb1976}
H.~J. Brascamp and E.~H. Lieb, \emph{On extensions of the {Brunn--Minkowski} and {Pr{\'e}kopa--Leindler} theorems, including inequalities for log concave functions, and with an application to the diffusion equation}, J. Funct. Anal. \textbf{22}~(\mbox{4}) (1976), 366--389.

\bibitem{Brezis2011}
H.~Brezis.
\newblock \emph{Functional Analysis, Sobolev Spaces and Partial Differential Equations}.
\newblock Universitext. Springer, New York, 2011.

\bibitem{Carlen1991}
E.~A. Carlen, \emph{Superadditivity of Fisher's information and logarithmic Sobolev inequalities}, J. Funct. Anal. \textbf{101}~(\mbox{1}) (1991), 194--211.

\bibitem{CarlesFerriere2021}
R.~Carles and G.~Ferriere, \emph{Logarithmic {Schr{\"o}dinger} equation with quadratic potential}, Nonlinearity \textbf{34}~(\mbox{12}) (2021), 8283--8310.

\bibitem{Cazenave1983}
T.~Cazenave, \emph{Stable solutions of the logarithmic {Schr{\"o}dinger} equation}, Nonlinear Anal. \textbf{7}~(\mbox{10}) (1983), 1127--1140.

\bibitem{CazenaveHaraux1980}
T.~Cazenave and A.~Haraux, \emph{{\'E}quations d'{\'e}volution avec non lin{\'e}arit{\'e} logarithmique}, Ann. Fac. Sci. Toulouse Math. (5) \textbf{2}~(\mbox{1}) (1980), 21--51.

\bibitem{ChenLuoPengZhongZhou2026}
H.~G. Chen, P.~Luo, S.~J. Peng, F.~L. Zhong, and Y.~Zhou.
\newblock \emph{Uniqueness of positive solutions of the {Lane--Emden} equation in smooth convex planar domains}.
\newblock Preprint, arXiv:2611.39692, 2026.

\bibitem{DAveniaMontefuscoSquassina2014}
P.~d'Avenia, E.~Montefusco, and M.~Squassina, \emph{On the logarithmic {Schr{\"o}dinger} equation}, Commun. Contemp. Math. \textbf{16}~(\mbox{2}) (2014), Paper No. 1350032, 15 pp.

\bibitem{DeMarchisGrossiIanniPacella2019}
F.~De~Marchis, M.~Grossi, I.~Ianni, and F.~Pacella, \emph{{Morse} index and uniqueness of positive solutions of the {Lane--Emden} problem in planar domains}, J. Math. Pures Appl. (9) \textbf{128} (2019), 339--378.

\bibitem{EstebanLions1982}
M.~J. Esteban and P.-L. Lions, \emph{Existence and non-existence results for semilinear elliptic problems in unbounded domains}, Proc. Roy. Soc. Edinburgh Sect. A \textbf{93}~(\mbox{1--2}) (1982), 1--14.

\bibitem{GalloMosconiSquassina2026}
M.~Gallo, S.~Mosconi, and M.~Squassina, \emph{Power law convergence and concavity for the logarithmic {Schr{\"o}dinger} equation}, Math. Ann. \textbf{395}~(\mbox{1}) (2026), Paper No. 21, 60 pp.

\bibitem{GalloSquassina2025}
M.~Gallo and M.~Squassina, \emph{Concavity and perturbed concavity for {$p$}-Laplace equations}, J. Differential Equations \textbf{440} (2025), Paper No. 113452, 67 pp.

\bibitem{GilbargTrudinger2001}
D.~Gilbarg and N.~S. Trudinger.
\newblock \emph{Elliptic Partial Differential Equations of Second Order}.
\newblock Classics in Mathematics. Springer-Verlag, Berlin, second edition, 2001.

\bibitem{Gross1975}
L.~Gross, \emph{Logarithmic {Sobolev} inequalities}, Amer. J. Math. \textbf{97}~(\mbox{4}) (1975), 1061--1083.

\bibitem{Kennington1985}
A.~U. Kennington, \emph{Power concavity and boundary value problems}, Indiana Univ. Math. J. \textbf{34}~(\mbox{3}) (1985), 687--704.

\bibitem{Korevaar1983}
N.~J. Korevaar, \emph{Convex solutions to nonlinear elliptic and parabolic boundary value problems}, Indiana Univ. Math. J. \textbf{32}~(\mbox{4}) (1983), 603--614.

\bibitem{KorevaarLewis1987}
N.~J. Korevaar and J.~L. Lewis, \emph{Convex solutions of certain elliptic equations have constant rank {Hessians}}, Arch. Ration. Mech. Anal. \textbf{97}~(\mbox{1}) (1987), 19--32.

\bibitem{LiMederskiZeng2026}
B.~H. Li, J.~Mederski, and X.~J. Zeng.
\newblock \emph{Ground states and sharp logarithmic {Sobolev} inequalities for logarithmic {Schr{\"o}dinger} equations with partial confinement}.
\newblock Preprint, arXiv:2610.13887, 2026.

\bibitem{Lin1994}
C.~S. Lin, \emph{Uniqueness of least energy solutions to a semilinear elliptic equation in {$\mathbb{R}^2$}}, Manuscripta Math. \textbf{84}~(\mbox{1}) (1994), 13--19.

\bibitem{PucciSerrinZou1999}
P.~Pucci, J.~Serrin, and H.~H. Zou, \emph{A strong maximum principle and a compact support principle for singular elliptic inequalities}, J. Math. Pures Appl. (9) \textbf{78}~(\mbox{8}) (1999), 769--789.

\bibitem{Schneider2014}
R.~Schneider.
\newblock \emph{Convex Bodies: The {Brunn--Minkowski} Theory}, volume 151 of \emph{Encyclopedia of Mathematics and its Applications}.
\newblock Cambridge University Press, Cambridge, second expanded edition, 2014.

\bibitem{Thangavelu1993}
S.~Thangavelu.
\newblock \emph{Lectures on Hermite and Laguerre Expansions}.
\newblock Number~42 in Mathematical Notes. Princeton University Press, Princeton, NJ, 1993.

\bibitem{Troy2016}
W.~C. Troy, \emph{Uniqueness of positive ground state solutions of the logarithmic {Schr{\"o}dinger} equation}, Arch. Ration. Mech. Anal. \textbf{222}~(\mbox{3}) (2016), 1581--1600.

\end{thebibliography}
\end{document}